\pdfoutput=1
\documentclass[11pt]{article}
\usepackage[letterpaper,margin=1in]{geometry}
\usepackage[T1]{fontenc}
\usepackage{amsmath}
\usepackage{amsthm}
\usepackage{newtxtext}
\usepackage{newtxmath}
\usepackage{bm}
\usepackage{algorithm}
\usepackage{algpseudocode}
\usepackage{graphicx}
\usepackage{booktabs}
\usepackage{enumitem}
\usepackage{url}
\usepackage[font=small,labelfont=bf,labelsep=period]{caption}
\usepackage{fancyhdr}
\usepackage[hidelinks]{hyperref}

\usepackage{natbib}
 \bibpunct[, ]{(}{)}{,}{a}{}{,}%
\makeatletter
\def\RUNAUTHOR#1{\gdef\@runauthor{#1}}
\def\RUNTITLE#1{\gdef\@runtitle{#1}}
\def\TITLE#1{\gdef\@ptitle{#1}}
\def\AUTHOR#1{\gdef\@pauthor{#1}}
\def\AFF#1{\gdef\@paff{#1}}
\def\EMAIL#1{\href{mailto:#1}{\nolinkurl{#1}}}
\long\def\ARTICLEAUTHORS#1{#1}
\long\def\ABSTRACT#1{\long\gdef\@pabstract{#1}}
\def\KEYWORDS#1{\gdef\@pkeywords{#1}}
\def\maketitle{%
  \thispagestyle{plain}%
  \begin{center}
  {\LARGE\bfseries\@ptitle\par}\vspace{12pt}
  {\large\@pauthor\par}\vspace{2pt}
  {\small December 2026\par}\vspace{4pt}
  {\small\@paff\par}
  \end{center}
  \vspace{8pt}
  \begin{quote}\small
  \noindent\textbf{Abstract.} \@pabstract\par\smallskip
  \noindent\textbf{Key words:} \@pkeywords
  \end{quote}\vspace{6pt}}
\makeatother

\theoremstyle{plain}
\newtheorem{theorem}{Theorem}
\newtheorem{lemma}{Lemma}
\newtheorem{corollary}{Corollary}
\newtheorem{proposition}{Proposition}
\newtheorem{assumption}{Assumption}
\theoremstyle{definition}
\newtheorem{example}{Example}

\newenvironment{proof}[1]{\par\smallskip\noindent\emph{#1}\ }{\par\smallskip}
\def\Halmos{\mbox{\quad$\square$}}

\long\def\TABLE#1#2#3{\caption{#1}\centering #2\par\vspace{4pt}{\footnotesize\raggedright #3\par}}
\long\def\FIGURE#1#2#3{\centering #1\caption{#2}{\footnotesize\raggedright #3\par}}

\makeatletter
\def\ECSwitch{%
  \clearpage
  \setcounter{section}{0}\renewcommand\thesection{EC.\arabic{section}}%
  \setcounter{equation}{0}\renewcommand\theequation{EC.\arabic{equation}}%
  \setcounter{table}{0}\renewcommand\thetable{EC.\arabic{table}}%
  \setcounter{figure}{0}\renewcommand\thefigure{EC.\arabic{figure}}%
  \fancyhead[L]{\small Online supplement to \@runauthor: \@runtitle}}
\def\ECHead#1{\par\noindent{\Large\bfseries #1\par}\vspace{10pt}}
\makeatother

\def\MANUSCRIPTNO#1{}
\newcommand{\RR}{\mathbb{R}}
\newcommand{\EE}{\mathbb{E}}
\newcommand{\PP}{\mathbb{P}}
\newcommand{\ip}[2]{\langle #1,#2\rangle}
\newcommand{\norm}[1]{\lVert #1\rVert}
\newcommand{\tp}{^{\top}}
\newcommand{\cX}{\mathcal{X}}
\newcommand{\cZ}{\mathcal{Z}}
\newcommand{\dual}{D_\Pi}
\newcommand{\Loss}{\mathrm{Loss}}
\providecommand{\argmin}{\operatorname*{arg\,min}}

\begin{document}

\RUNAUTHOR{Catal\'an}
\RUNTITLE{Pricing the Feedback}
\TITLE{Pricing the Feedback: When Decision-Focused Learning Retrains on Its Own Decisions}

\ARTICLEAUTHORS{%
\AUTHOR{Andr\'es H. Catal\'an}
\AFF{Department of Engineering Sciences, Universidad Andres Bello, Vi\~na del Mar 2531015, Chile}
}

\ABSTRACT{%
Decision-focused learning trains prediction or decision rules on the cost of the decisions they induce. Such rules are retrained on data that their own decisions helped to generate: more bicycles at a station attract more riders. Retraining, when it converges, settles at an equilibrium that is not optimal, and a backtest cannot reveal the gap. For two-stage linear programs with recourse, the recourse duals tell how to compare methods once each has converged, how much ignoring the feedback costs, and how to remove the loss. They bracket the real cost difference between any two rules and certify optimality, also for integer decisions. They define a feedback price that governs the ranking of methods and the loss, which is quadratic in the feedback. They explain why backtests mislead: a bias that costs little on history can gain or lose much more at equilibrium. Adding the price to the first-stage costs turns retraining into a descent method on the real cost and, unlike substituting the feedback, leaves the constraints and their sparsity unchanged. In a semi-real San Francisco bike-share study with feedback calibrated from a published elasticity, decision-focused learning wins nearly every backtest, yet at equilibrium a method given the feedback always beats it, and from twice the calibrated strength so does a sample-average rule that ignores the feedback. Its loss grows at least quadratically with the feedback; the correction removes it. With spillovers between stations, substitution makes the program seven times larger, for the same equilibrium. From the data of decision-focused learning, the dual bracket identifies the better rule in all 250 comparisons when the feedback is known and in most when it is misspecified by 30\%. At the calibrated strength, which likely overstates the response, the loss is 0.3\% of the controllable cost; it is large only under stress.
}%


\maketitle

\section{Introduction}\label{sec:intro}

Data-driven operations increasingly train their decision rules on the cost of the decisions those rules induce rather than on forecast accuracy. The idea, known as decision-focused learning (DFL), smart predict-then-optimize or application-driven learning, has produced a large body of methods and benchmarks \citep{donti2017,wilder2019,elmachtoub2022,mandi2024,sadana2025}. In practice a trained rule is not used once. It is deployed, new data arrive, and it is retrained. When the decisions themselves affect the data, each training set reflects the rule that came before. A bike-share operator who stocks more bicycles at a station observes more rentals there, because availability attracts riders \citep{kabra2020}; an airline that protects more seats for a fare class observes more requests for that class; a retailer that displays more inventory sells more. Revenue management learned long ago that ignoring this effect can make protection levels spiral down \citep{cooper2006,lee2012}.

Retraining under such feedback converges, when it converges, to a rule that is optimal for the data it generates but not for the real cost, which accounts for the response of demand. Machine learning knows this gap as the difference between performatively stable and performatively optimal points \citep{perdomo2020}. Two of its consequences matter in operations and have received little attention there. The first concerns evaluation. Methods are compared by backtests on historical data, yet each method, once deployed and retrained, settles at its own equilibrium, and the ranking at equilibrium can differ from the ranking in the backtest. The second concerns the remedy. Planners solve the same two-stage program at every retraining round, and a correction that requires a new training paradigm or a differentiable model of the distribution shift is unlikely to be adopted.

We study both issues for two-stage linear programs with recourse in which demand responds linearly to the deployed first-stage decision. The tool that resolves them is one every linear programming solver already returns: the vector of recourse duals. Our contributions are the following.
\begin{enumerate}[leftmargin=*,label=(\roman*),itemsep=1pt,topsep=2pt]
\item \emph{Evaluation at equilibrium.} The real cost difference between any two rules lies between two computable bounds, each equal to their historical cost difference plus a dual-weighted response term. The bracket requires only historical data, recourse duals and a model of the response, it holds for arbitrary classes of rules, including nonconvex and integer ones, and it yields a simple certificate under which the DFL equilibrium is optimal.
\item \emph{Ranking of methods.} A competing method that differs from DFL by a small static bias pays for it to second order on historical data but gains or loses to first order at its equilibrium, because retraining amplifies the bias through the inverse of $I-J$, where $J$ is the Jacobian of the retraining map. The biases that win form a half-space defined by an effective feedback price. When a first-stage constraint binds, only the projection of the price on the active face matters, and in programs with square technology matrices the price does not depend on the demand distribution.
\item \emph{Size of the loss.} The loss of the DFL equilibrium is at most the squared projected price divided by twice the curvature of the real cost, so it grows with the square of the feedback. Newsvendor-type programs admit exact laws: with uniform baseline demand the equilibrium loses exactly the fraction $\gamma^2$ of the optimal profit, where $\gamma$ is the feedback coefficient; with several products the fraction is a Rayleigh quotient of the scaled feedback matrix; and no distribution-free bound below the trivial one exists.
\item \emph{Correction.} Adding the feedback price, a vector of duals evaluated at the deployed decision, to the first-stage costs of the DFL training problem turns retraining into a descent method on the real cost whose fixed points are exactly the real optima, whether or not uncorrected retraining converges. Without a proximal term, as in our case study, each round is a linear program of the same size as DFL; the descent guarantee holds for the population and, when the training problem is not strongly convex, needs a proximal term that makes each round a convex quadratic program. When the feedback is known and linear, substituting it reaches the same optimum in one program; the correction differs in form, since it leaves the constraints of the training program, and their sparsity, unchanged.
\item \emph{Evidence.} Every constant and example is verified numerically, and a semi-real case of bicycle allocation in San Francisco, with 593{,}398 real trips and feedback calibrated from a published elasticity of ridership to availability, puts the theory to work. DFL has the lowest backtest cost in 49 of 50 split-scenario combinations and is never the best method at equilibrium: a method that is given the feedback always beats it, and from twice the calibrated feedback so does a sample-average rule that is not, although that rule never wins a backtest. Its loss grows at least with the square of the feedback, and the correction removes it. Computed from the data that DFL itself generates, the dual bracket identifies the better rule in all 250 comparisons we ran when $\Gamma$ is known, including the 148 in which the backtest points the wrong way.
\end{enumerate}
Several ingredients are known, and we credit them where they appear. That stable points need not be optimal is the starting point of performative prediction, and the linear response is the location family of \citet{miller2021}. Adding a distribution-shift term to the gradient is the idea behind performative gradient descent \citep{izzo2021} and the adaptive gradient method of \citet{narang2023}, and our convergence argument is the descent argument of successive convex approximation \citep{scutari2014}. What is new is the dual bracket and its use to compare training methods at their equilibria, the order law and its version on active faces, the exact loss laws, the expression of the correction as a change of first-stage costs in a program the planner already solves, and a data study that puts these results to work.

\subsection{Related Literature}\label{sec:lit}

Our question sits where three literatures meet: decision-focused learning, performative prediction and stochastic programming with decision-dependent uncertainty. Each has looked at part of it, and we take them in turn before closing with bike sharing.

\emph{Decision-focused learning and estimate-then-optimize.} The idea of training a predictor for the decision it feeds, rather than for its accuracy, took shape in the work of \citet{donti2017}, \citet{wilder2019} and \citet{elmachtoub2022}, and the surveys of \citet{mandi2024} and \citet{sadana2025} show how quickly the field has grown since. Prescriptive methods that dispense with the forecast altogether, such as those of \citet{bertsimas2020} and \citet{ban2019}, pursue the same goal, and \citet{loke2026} blend estimation and decision losses through decision-driven regularization. A related line of work asks when integration actually pays off: \citet{elmachtoub2023} compare estimate-then-optimize, integrated estimation and sample average approximation through stochastic dominance, and \citet{lan2025} characterize the directions of misspecification that leave the decision unaffected, a static counterpart of the half-space we find at equilibrium. Closest to our application, \citet{homem2026} characterize application-driven optimal point forecasts for two-stage programs and test them on the San Francisco bike-share data that we also use, while \citet{diasgarcia2025} develop application-driven learning in closed loop with the optimization model. \citet{rodriguezdiaz2025} also bring duals into decision-focused learning, although to build surrogate losses rather than to account for feedback. All of these works take demand to be unaffected by the decisions, and that is the assumption we drop.

\emph{Performative prediction.} Machine learning studies models whose predictions shift the data they are later evaluated on under the name of performative prediction. \citet{perdomo2020} separate performatively stable points, which repeated retraining reaches, from performatively optimal ones, and later work develops stochastic optimization for this setting \citep{mendler2020,drusvyatskiy2023}, methods that target the optimum directly \citep{miller2021,izzo2021}, plug-in estimation of the distribution map \citep{linzrnic2024}, regret bounds \citep{jagadeesan2022} and tight convergence bounds for retraining \citep{khorsandi2025}. \citet{miller2021}, whose location family is our response model, give conditions under which the performative risk is convex and propose to estimate the map from randomized deployments and then minimize the plug-in objective. \citet{narang2023} study the same family in games and correct the gradient with an estimate of the map learned online from injected noise, the template that our online experiment follows. In that vocabulary, the historical cost $G$ defined below is the decoupled performative risk and the DFL equilibrium is a stable point. The guarantees of this literature rest on Lipschitz constants of the loss and on the sensitivity of the distribution map. We trade that generality for the structure of linear programs, which buys two-sided bounds, exact loss laws and a correction written in duals, and we use it to compare training methods with one another rather than a single method with its optimum.

\emph{Decision-dependent uncertainty.} Operations research has long modeled decisions that change the distribution of the uncertainty they face. \citet{jonsbraten1998} and \citet{goel2006} introduced stochastic programs with decision-dependent uncertainty, \citet{hellemo2018} classify the ways in which decisions can shape probabilities, and two recent papers solve two-stage programs with endogenous uncertainty through a transformation of random variables \citep{bazotte2026} and plan production when supply responds to the plan \citep{hewitt2025}. These papers assume that the planner knows how the uncertainty depends on the decisions and optimize accordingly. Within decision-focused learning, \citet{ellinas2024}, \citet{cristian2025} and \citet{wang2025} train models that account for the dependence. Our question is a different one: what happens when a method that ignores the dependence is retrained on its own data, how such methods compare once they have converged, and how the loop can be corrected cheaply. Revenue management met a version of this question early. \citet{cooper2006} showed how ignoring the response of demand makes protection levels spiral down, and \citet{lee2012} analyzed a decision maker who ignores the dependence and repeatedly orders a quantile of the empirical distribution of the demand observed so far. They prove that this process converges, for demand with finite support, under contraction or monotonicity conditions. For demand in a location family whose location depends on the order, they characterize its limit and the true optimum, and they show that the profit at the limit can be an arbitrarily small fraction of the optimal one. The equilibrium and the optimum of our newsvendor are the linear case of their equations; what we add for that case is the comparison of competing methods at their equilibria and exact expressions for the loss.

\emph{Bike sharing.} Station inventory, dock capacity and rebalancing are well-studied problems \citep{raviv2013,schuijbroek2017,datner2019,freund2022}, and \citet{kabra2020} provide causal evidence that availability increases ridership. We use the San Francisco system as a testbed in which baseline demand is real and the feedback channel is calibrated and documented.

Section~\ref{sec:model} sets up the model, Sections~\ref{sec:eval} to \ref{sec:corr} develop the bracket and the order of methods, the size of the loss and the correction, Section~\ref{sec:comp} puts them to work and Section~\ref{sec:disc} discusses limitations. Proofs and computational details are in the online supplement.

\section{Model}\label{sec:model}

A planner observes a context $z\in\cZ$ drawn from $P_Z$ and chooses a first-stage decision in $X\subseteq\RR^d$. A \emph{rule} is a measurable map $x:\cZ\to X$, and the planner restricts attention to a class $\cX$ of rules, which may be nonconvex and misspecified. The cost of decision $x$ under demand $\xi\in\RR^m$ is
\begin{equation}\label{eq:cost}
F(x,\xi)=c\tp x+Q(x,\xi),\qquad Q(x,\xi)=\min_{y\ge0}\bigl\{q\tp y:\ Wy\ge\xi-Tx\bigr\}.
\end{equation}
Demand responds to the rule in place. When rule $v$ is deployed, the planner observes $\xi=\omega+\Gamma v(z)$, where $\omega$ is exogenous randomness and $\Gamma\in\RR^{m\times d}$ is the feedback matrix. We write
\[
G(x,v)=\EE\bigl[F\bigl(x(z),\,\omega+\Gamma v(z)\bigr)\bigr],\qquad R(x)=G(x,x),
\]
for the \emph{historical cost} of rule $x$ on data generated under rule $v$ and for the \emph{real cost} of $x$. Training on historical data generated under $v$ means minimizing $G(\cdot,v)$. This is what DFL does, whether the rule is a decision rule or a point forecast plugged into the program, as in \citet{homem2026}. Retraining is the iteration $x_{t+1}\in\argmin_{x\in\cX}G(x,x_t)$, and a \emph{DFL equilibrium} is a rule $x_S\in\argmin_{x\in\cX}G(x,x_S)$. The \emph{historical deficit} of a rule, $B(x)=G(x,x_S)-G(x_S,x_S)\ge0$, is the amount by which it loses to the equilibrium in a backtest on the equilibrium data. ``Classical'' or estimate-then-optimize methods fit a forecast by a statistical loss and then optimize; they define their own retraining maps and therefore their own equilibria.

\begin{assumption}[Recourse]\label{ass:recourse}
$W$ and $q$ are fixed, and the dual feasible set $\Pi=\{\pi\ge0:W\tp\pi\le q\}$ is nonempty and bounded, with vertices $\pi_1,\dots,\pi_N$ and $\dual=\max_k\norm{\pi_k}$.
\end{assumption}

\begin{assumption}[Noise]\label{ass:noise}
$\EE\norm{\omega}<\infty$, and conditionally on $z$: (a) $(\pi_j-\pi_k)\tp\omega$ has no atoms for all vertices $\pi_j\neq\pi_k$; (b) $\omega$ has a density $f_z$ with $\bar f_1=\sup_z\int\norm{\nabla f_z}<\infty$.
\end{assumption}

Under Assumption~\ref{ass:recourse}, $Q(x,\xi)=\varphi(\xi-Tx)$ with $\varphi(h)=\max_k\pi_k\tp h$, and we write $\pi(x,\xi)$ for a measurable selection of optimal recourse duals. Define $\Phi_z(h)=\EE[\varphi(\omega+h)\mid z]$, so that
\begin{equation}\label{eq:Gphi}
G(x,v)=\EE\bigl[c\tp x(z)+\Phi_z\bigl(\Gamma v(z)-Tx(z)\bigr)\bigr],\qquad R(x)=\EE\bigl[c\tp x(z)+\Phi_z\bigl((\Gamma-T)x(z)\bigr)\bigr].
\end{equation}

\begin{lemma}[Smoothness]\label{lem:smooth}
Under Assumption~\ref{ass:recourse}, $\Phi_z$ is convex and $\dual$-Lipschitz. Under Assumption~\ref{ass:noise}(a) it is continuously differentiable with $\nabla\Phi_z(h)=\EE[\pi(\omega+h)\mid z]$ for every selection of duals. Under Assumption~\ref{ass:noise}(b) it is twice continuously differentiable with $\norm{\nabla^2\Phi_z}\le L_\Phi:=\dual\bar f_1$.
\end{lemma}

The real cost $R$ is therefore convex in the rule, and the derivative of $G$ in its second argument is a vector of expected duals. We call
\begin{equation}\label{eq:price}
g=\Gamma\tp\,\EE\bigl[\pi\bigl(x_S,\ \omega+\Gamma x_S\bigr)\bigr]
\end{equation}
the \emph{feedback price}: the marginal value, at the DFL equilibrium, of the demand that the decision itself induces. If the cost has an additional term $l\tp\xi$, for instance a revenue proportional to demand, every statement below holds with $\pi$ replaced by $l+\pi$, and with $\dual$ replaced by $\max_k\norm{l+\pi_k}$ in the certificate of Corollary~\ref{cor:bracket}. Absence of atoms suffices for first-order statements, and a density with integrable gradient gives the bounded curvature that the order law uses. A uniform density is not covered by Assumption~\ref{ass:noise}(b), so we compute our uniform examples directly.

\section{Evaluating and Ranking Methods at Equilibrium}\label{sec:eval}

We first compare two rules, from data that only one of them generated, and then two training methods at their equilibria.

\subsection{A Dual Bracket}

\begin{theorem}[Sandwich]\label{thm:sandwich}
Let Assumption~\ref{ass:recourse} hold and let $x,v$ be rules with $\EE\norm{x(z)},\EE\norm{v(z)},\EE\norm{\omega}<\infty$. Put $\xi_v=\omega+\Gamma v(z)$, $\xi_x=\omega+\Gamma x(z)$, $\Delta\xi=\xi_x-\xi_v$ and $B_v(x)=G(x,v)-G(v,v)$. Then
\begin{equation}\label{eq:sandwich}
B_v(x)+\EE\ip{\pi(x,\xi_v)}{\Delta\xi}\ \le\ R(x)-R(v)\ \le\ B_v(x)+\EE\ip{\pi(x,\xi_x)}{\Delta\xi}.
\end{equation}
Under Assumption~\ref{ass:noise}(b) the two bounds differ by at most $L_\Phi\EE\norm{\Gamma(x(z)-v(z))}^2$. The two inequalities hold for any measurable response $\xi(v,\omega)$ in place of $\omega+\Gamma v$; the bound on their difference uses the additive form.
\end{theorem}

\begin{proof}{Proof.}
For fixed $z$ and $\omega$, $Q(x(z),\cdot)$ is convex with subgradients $\pi(x,\xi_v)$ at $\xi_v$ and $\pi(x,\xi_x)$ at $\xi_x$, so $\ip{\pi(x,\xi_v)}{\Delta\xi}\le Q(x(z),\xi_x)-Q(x(z),\xi_v)\le\ip{\pi(x,\xi_x)}{\Delta\xi}$. Taking expectations, the first-stage costs cancel and $G(x,x)-G(x,v)$ is bracketed; adding $B_v(x)$ gives \eqref{eq:sandwich}, because $R(x)-R(v)=[G(x,x)-G(x,v)]+B_v(x)$. The gap equals $\EE\ip{\nabla\Phi_z(h+\Delta\xi)-\nabla\Phi_z(h)}{\Delta\xi}$ with $h=\Gamma v(z)-Tx(z)$, which Lemma~\ref{lem:smooth} bounds.\Halmos
\end{proof}

With $v=x_S$, the deficit $B_{x_S}(x)=B(x)$ is exactly what a backtest measures, and the bracket adds the dual-weighted response that the backtest leaves out. Under the linear response the inner products read $\EE\ip{\Gamma\tp\pi}{x(z)-x_S(z)}$, which gives the result a plain interpretation: a rule beats DFL in real cost only if it moves against the dual-weighted response by more than its historical deficit.

\begin{corollary}[Bracket and certificate]\label{cor:bracket}
For $x\in\cX$ let $\ell^-(x)=-B(x)-\EE\ip{\pi(x,\xi_x)}{\Delta\xi}$ and $\ell^+(x)=-B(x)-\EE\ip{\pi(x,\xi_{x_S})}{\Delta\xi}$. Then $\sup_{\cX}\ell^-\le R(x_S)-\inf_{\cX}R\le\sup_{\cX}\ell^+$. In particular, if $B(x)\ge\dual\,\EE\norm{\Gamma(x(z)-x_S(z))}$ for every $x\in\cX$, then $x_S$ minimizes the real cost over $\cX$.
\end{corollary}

The corollary requires no convexity of the class. When $\cX$ is finite, as with a lattice of lot sizes, both sides are finite maxima of quantities computable from the historical sample, the recourse duals and a model of the response. The certificate says that feedback weaker than the historical margin of the equilibrium is harmless. Continuous decisions have no such margin. At an interior equilibrium the gradient of the real cost equals the price, so any nonzero price produces a loss, but on a face of $X$ a nonzero price can leave the equilibrium optimal, as Example~\ref{ex:capacity} shows with symmetric margins.

\subsection{The Order of Two Methods at Equilibrium}

Let the rules be parametrized, $\cX=\{x_\theta:\theta\in\Theta\}$ with $\Theta\subseteq\RR^p$ open, and write $\rho(\theta,\vartheta)=G(x_\theta,x_\vartheta)$ and $r(\theta)=\rho(\theta,\theta)$. The DFL training map is $\beta(\vartheta)\in\argmin_\theta\rho(\theta,\vartheta)$ and $\theta_S=\beta(\theta_S)$. Decision rules that are affine in the context, point-forecast classes $x_\theta(z)\in\argmin_{x\in X}F(x,\Psi(\theta,z))$, and decisions without context ($x_\theta=\theta$) are special cases; in the first and the last, $\rho(\cdot,\vartheta)$ is convex.

\begin{lemma}[Jacobian and price]\label{lem:jac}
Let $\rho$ be twice continuously differentiable near $(\theta_S,\theta_S)$ with $K=\nabla^2_{11}\rho(\theta_S,\theta_S)\succ0$, and let either $\Theta$ be convex and $\rho(\cdot,\vartheta)$ convex for $\vartheta$ near $\theta_S$, or $\beta$ denote the branch of local minimizers through $\theta_S$. Then near $\theta_S$ the map $\beta$ is single valued and continuously differentiable with $J=D\beta(\theta_S)=-K^{-1}C$, $C=\nabla^2_{12}\rho(\theta_S,\theta_S)$, and $\nabla r(\theta_S)=g_\theta:=\nabla_2\rho(\theta_S,\theta_S)$. Under Assumptions~\ref{ass:recourse}--\ref{ass:noise}(a) and a local Lipschitz condition on $\theta\mapsto x_\theta(z)$,
\begin{equation}\label{eq:gtheta}
g_\theta=\EE\bigl[D_\theta x_{\theta_S}(z)\tp\,\Gamma\tp\,\EE[\pi(x_S,\xi_{x_S})\mid z]\bigr],
\end{equation}
which equals the feedback price \eqref{eq:price} when $x_\theta=\theta$.
\end{lemma}

A competing method is described by its own training map $\beta_M$. Its \emph{static bias} is $b(\vartheta)=\beta_M(\vartheta)-\beta(\vartheta)$, its deviation from DFL on the same data, and we embed it in the family $\beta_\varepsilon=\beta+\varepsilon b$.

\begin{assumption}[Regular equilibrium]\label{ass:regular}
On a closed ball $\mathbb B$ around $\theta_S$: $\beta$ is continuously differentiable with a Lipschitz derivative; $I-J$ is invertible; $\nabla r$ is Lipschitz; and $b$ is bounded and Lipschitz.
\end{assumption}

Invertibility of $I-J$ means that $\theta_S$ is a nondegenerate zero of $\theta\mapsto\nabla_1\rho(\theta,\theta)$. It does \emph{not} require retraining to converge, which would need the spectral radius of $J$ to be below one.

\begin{theorem}[Order at equilibrium]\label{thm:order}
Under Assumption~\ref{ass:regular} there are constants $\varepsilon_0,C_1,C_2>0$, given explicitly in \eqref{eq:EC-constants} of the online supplement, such that for $\lvert\varepsilon\rvert\le\varepsilon_0$:
\begin{enumerate}[label=(\alph*),nosep]
\item the method $\beta_\varepsilon$ has exactly one equilibrium $\theta(\varepsilon)$ in a ball around $\theta_S$ whose radius, given in the online supplement, does not depend on $\varepsilon$, and $\norm{\theta(\varepsilon)-\theta_S-\varepsilon(I-J)^{-1}b(\theta_S)}\le C_1\varepsilon^2$;
\item $\bigl\lvert r(\theta(\varepsilon))-r(\theta_S)-\varepsilon\ip{p_S}{b(\theta_S)}\bigr\rvert\le C_2\varepsilon^2$, with the \emph{effective price} $p_S=(I-J)^{-\top}g_\theta$;
\item if $m_1I\preceq\nabla^2_{11}\rho(\cdot,\vartheta)\preceq L_1I$ between $\beta(\vartheta)$ and $\beta_\varepsilon(\vartheta)$, the biased method loses on data generated under $\vartheta$ by an amount between $\tfrac{m_1}{2}\varepsilon^2\norm{b(\vartheta)}^2$ and $\tfrac{L_1}{2}\varepsilon^2\norm{b(\vartheta)}^2$.
\end{enumerate}
\end{theorem}

\begin{corollary}[Backtests and equilibria rank by different orders]\label{cor:halfspace}
Let $s=\ip{p_S}{b(\theta_S)}$. If $s<0$, then for $0<\varepsilon<\min\{\varepsilon_0,\lvert s\rvert/C_2\}$ the biased method has a strictly lower real cost at its equilibrium than DFL, by $\varepsilon\lvert s\rvert+O(\varepsilon^2)$, although by part (c) it loses every backtest on data generated under a $\vartheta$ with $b(\vartheta)\ne0$ and $m_1>0$, by a term of order $\varepsilon^2$. To first order, the biases that beat DFL at equilibrium form the open half-space $\{b:\ip{p_S}{b}<0\}$, and no biased method improves on DFL to first order if and only if $g_\theta=0$.
\end{corollary}

The quantity that is second order in a backtest is the static bias $b$, whereas the quantity that is first order at equilibrium is the \emph{amplified} bias $(I-J)^{-1}b$. The amplification is precisely what a retraining loop adds: with positive feedback and $J=\gamma I$, a bias of one unit moves the equilibrium by $1/(1-\gamma)$ units. Theorem~\ref{thm:order} is local and relies on an interior, regular equilibrium, an assumption the next subsection removes. Its constants are conservative but explicit, and in the numerical check of Section~\ref{sec:EC-verif} the errors in parts (a) and (b) stay well below $C_1\varepsilon^2$ and $C_2\varepsilon^2$.

\subsection{Binding First-Stage Constraints}\label{sec:face}

In capacitated programs the DFL equilibrium often lies on a face of $X$. Assumption~\ref{ass:regular} then fails in decision space, because the equilibrium is a boundary point, and also in point-forecast classes, because the parameters that would move the decision off the face are flat directions of $\rho$. The following example shows that the interior formula can then give the wrong sign.

\begin{example}[Shared capacity]\label{ex:capacity}
Let $d=m=2$, $F(x,\xi)=c\tp x-\sum_ip_i\min(x_i,\xi_i)$ on $X=\{x\ge0:x_1+x_2\le10\}$, and $\xi=\omega+0.2x$ with $\omega_1,\omega_2$ independent and uniform on $[0,10]$, $p=(3,2)$ and $c=(1,1)$. The DFL equilibrium is $x_S=(6.5,3.5)$, where the capacity binds; the real optimum $x^\star=(7.125,2.875)$ lies on the same face, and the loss is $0.0625$. A method that trains by $\min_{x\in X}\{G(x,v)-\varepsilon\tilde b\tp x\}$ changes the real cost at its equilibrium by $0$, $-0.5\varepsilon$ and $+0.5\varepsilon$ to first order for $\tilde b=(1,1)$, $(1,0)$ and $(0,1)$, while the interior formula predicts $-2.0\varepsilon$, $-1.3\varepsilon$ and $-0.7\varepsilon$. With symmetric margins, $p=(2,2)$, the equilibrium and the optimum coincide at $(5,5)$, so DFL loses nothing although $g=(-0.16,-0.16)\ne0$.
\end{example}

\begin{proposition}[Equilibria on a face]\label{prop:face}
Let $x_\theta=\theta$, $X=\{x:Ex\le e\}$, let $E_A$ be the rows active at $x_S$ and $Z$ an orthonormal basis of the null space of $E_A$. Assume $E_A$ has full row rank with positive multipliers in $\min_{x\in X}G(x,x_S)$, $G$ is three times continuously differentiable near $(x_S,x_S)$, $G(\cdot,v)$ is convex for $v$ near $x_S$, $K_F=Z\tp\nabla^2_{11}G(x_S,x_S)Z\succ0$, and $I-J_F$ is invertible, where $J_F=-K_F^{-1}Z\tp\nabla^2_{12}G(x_S,x_S)Z$. Then for small $\lvert\varepsilon\rvert$ the method $\beta_\varepsilon(v)\in\argmin_{x\in X}\{G(x,v)-\varepsilon\tilde b\tp x\}$ has exactly one equilibrium $x(\varepsilon)$ near $x_S$, it lies on the active face, and
\[
R(x(\varepsilon))-R(x_S)=\varepsilon\,\ip{Z\tp g}{(I-J_F)^{-1}K_F^{-1}Z\tp\tilde b}+O(\varepsilon^2).
\]
Only the component $Z\tp g$ of the price along the face matters; if $Z\tp g=0$ no method of this form improves on DFL to first order.
\end{proposition}

In Example~\ref{ex:capacity}, $Z\tp g=-0.2/\sqrt2$, $K_F=0.25$ and $J_F=0.2$, so the formula gives $-0.5(\tilde b_1-\tilde b_2)$, which matches all three values. Strict complementarity matters. With a degenerate multiplier the first-order effect is positively homogeneous but no longer linear in the bias, and the set of winning biases becomes a union of cones; Section~\ref{sec:EC-face} works out an instance.

\subsection{Closed Forms}

\begin{proposition}[Two-stage linear programs]\label{prop:lp}
Under Assumptions~\ref{ass:recourse} and \ref{ass:noise}(b), without context and with $x_S$ interior, let $H=\nabla^2\Phi((\Gamma-T)x_S)$ with $T\tp HT\succ0$. Then $K=T\tp HT$, $C=-T\tp H\Gamma$, $J=(T\tp HT)^{-1}T\tp H\Gamma$ and $g=\Gamma\tp\EE[\pi]$. If moreover $m=d$, $T$ and $T-\Gamma$ are invertible and $\Phi$ is strictly convex with $T^{-\top}c$ in the range of $\nabla\Phi$, then $J=T^{-1}\Gamma$, the expected dual at equilibrium is $T^{-\top}c$, the feedback price $g=\Gamma\tp(l+T^{-\top}c)$ does not depend on the distribution of $\omega$, and a method with constant static bias $b$ has equilibrium $x_S+(T-\Gamma)^{-1}Tb$.
\end{proposition}

The price vanishes when only mismatch is costly. In a newsvendor with overage cost $c_o$ and underage cost $c_u$, we have $c=c_o$ and $l=-c_o$, so $g=0$ for every feedback and the DFL equilibrium is optimal. In the profit version, $F(x,\xi)=cx-p\min(x,\xi)$, we have $l=-p$ and $g=-\gamma(p-c)$: the price is the unit margin times the response, and it is nonzero whenever demand has value. For this newsvendor with $\xi=W+\gamma x$, $\gamma<1$, critical ratio $\alpha=1-c/p$ and net stock $t=(1-\gamma)x$, the equilibrium and the optimum follow from the equations that \citet{lee2012} derive for a location family, and the next result adds which forecasting errors win.

\begin{proposition}[Newsvendor]\label{prop:nv}
Let $F_W$ be continuous and strictly increasing on an interval that supports $W$, with quantile function $q$, and let $\alpha_\gamma=\alpha/(1-\gamma)<1$. The DFL equilibrium has net stock $q(\alpha)$, the real optimum $q(\alpha_\gamma)$, and any method whose equilibrium has net stock $t_M$ satisfies $R(t_M)-R(t_S)=p\int_{q(\alpha)}^{t_M}(F_W(s)-\alpha_\gamma)\,ds$. For $0<\gamma<1-\alpha$, the method beats DFL if and only if $t_M>q(\alpha)$ and the average of $F_W$ over $[q(\alpha),t_M]$ is below $\alpha_\gamma$. In particular, a method that fits a normal distribution to the observed demand beats DFL only if the standardized $\alpha$-quantile of $W$ is below the normal one.
\end{proposition}

A method wins at equilibrium when it errs in the direction that the feedback rewards, and not by too much. For the normal fit, the Cornish--Fisher expansion suggests right-skewed demand and central critical ratios; the rule is approximate, and for exponential demand the necessary condition holds exactly for $0.23<\alpha<0.89$. Which method that is depends on the shape of the demand distribution rather than on the method itself, so the frequency with which a classical method beats DFL says little in isolation. On a grid of 188 cells, for instance, a forecast based on a fitted normal distribution beats DFL in 157 to 171 cells for right-skewed families and in none for a left-skewed one.

Equilibria exist for compact convex parameter sets and continuous training objectives that are quasi-convex in the trained rule, by Kakutani's theorem, the argument that \citet{perdomo2020} use for convex losses. Nonconvex classes need not have one. In the newsvendor with $p=2$, $c=1$, $W\equiv1$, $\gamma=-0.6$ and the class $\{0,1\}$, the best response to $0$ is $1$ and the best response to $1$ is $0$, so retraining cycles forever. When there are several equilibria, Theorem~\ref{thm:sandwich} applies to each of them.

\section{How Much Does Ignoring the Feedback Cost?}\label{sec:size}

The order law says which errors pay at equilibrium; a planner also wants to know how much DFL itself gives up. Without context, let $x^\star$ minimize the real cost and $\Loss=R(x_S)-R(x^\star)$.

\begin{proposition}[Quadratic law]\label{prop:quad}
Let $X$ be closed and convex, Assumptions~\ref{ass:recourse}--\ref{ass:noise}(a) hold, and $\delta=x_S-x^\star$.
\begin{enumerate}[label=(\alph*),nosep]
\item If $R$ is $\mu$-strongly convex on the segment $[x^\star,x_S]$, then $\tfrac\mu2\norm{\delta}^2\le\Loss\le\ip{g}{\delta}-\tfrac\mu2\norm{\delta}^2\le\norm{g}^2/(2\mu)$. If in addition $x^\star$ lies in the affine hull of the active face of Proposition~\ref{prop:face}, then $\Loss\le\norm{Z\tp g}^2/(2\mu)$.
\item Let $X=\RR^d$, $\Gamma=\varepsilon\Gamma_0$, let $x_0$ minimize the cost without feedback with $K_0=T\tp\nabla^2\Phi(-Tx_0)T\succ0$, and let $\tilde\pi_0=l+\nabla\Phi(-Tx_0)$. If the density of $\omega$ has integrable second derivatives, then $\Loss(\varepsilon)=\tfrac{\varepsilon^2}{2}\tilde\pi_0\tp\Gamma_0K_0^{-1}\Gamma_0\tp\tilde\pi_0+O(\lvert\varepsilon\rvert^3)$.
\end{enumerate}
\end{proposition}

The loss is thus a squared price divided by a curvature, and it is quadratic in the strength of the feedback. Part (a) needs no interiority. One might hope for the matching lower bound $\norm{g}^2/(2L)$ when the curvature is bounded by $L$ on the segment, but it fails in dimension two or more; Section~\ref{sec:EC-r3} constructs a counterexample. The lower bound does hold with global curvature bounds, because the loss is the Bregman divergence of the conjugate of $R$ between $g$ and $0$, as Section~\ref{sec:EC-quad} explains. For newsvendor-type programs the law becomes exact.

\begin{theorem}[Exact laws]\label{thm:laws}
(a) In the newsvendor of Proposition~\ref{prop:nv} with $W\ge0$, $\gamma\ne0$ and $\gamma<1-\alpha$, let $\Pi^\star$ be the optimal expected profit. Then $\Loss=p\int_{\min\{\alpha,\alpha_\gamma\}}^{\max\{\alpha,\alpha_\gamma\}}\lvert\alpha_\gamma-u\rvert\,dq(u)$. If $W$ is uniform on $[0,b]$ and $\gamma>0$, then $\Loss/\Pi^\star=\gamma^2$ for every $\alpha$, $b$ and $\gamma$. If $W$ has a nonincreasing density on a support that starts at zero, $\Loss/\Pi^\star\ge\gamma^2$; if it has a nondecreasing density, $\Loss/\Pi^\star\le\gamma^2$. If demand is nonnegative at the equilibrium, $\Loss/\Pi^\star\le1$, and the value $1$ is approached by two-point distributions, so no smaller distribution-free bound exists.

(b) With $d=m$ products, $F(x,\xi)=c\tp x-\sum_ip_i\min(x_i,\xi_i)$, $\xi=\omega+\Gamma x$, each $\omega_i$ uniform on $[0,b_i]$ with arbitrary dependence, $D=\mathrm{diag}(p_i/b_i)$, $I-\Gamma$ invertible and effective margins $\tilde m=(I-\Gamma)^{-\top}(p-c)$ with $0\le\tilde m_i\le p_i$,
\[
\frac{\Loss}{\Pi^\star}=\frac{\tilde m\tp\Gamma D^{-1}\Gamma\tp\tilde m}{\tilde m\tp D^{-1}\tilde m}\ \le\ \bigl\lVert D^{-1/2}\Gamma\tp D^{1/2}\bigr\rVert^2,
\]
with equality when $D^{-1/2}\tilde m$ is a leading right singular vector of $D^{-1/2}\Gamma\tp D^{1/2}$; if $\Gamma=\gamma I$ the ratio is $\gamma^2$.
\end{theorem}

With uniform baseline demand starting at zero, DFL retraining keeps exactly the fraction $1-\gamma^2$ of the attainable profit, whatever the margin. The uniform case is extremal within two shape classes, in opposite directions, and without a shape restriction the equilibrium can lose almost all of the attainable profit, in line with \citet{lee2012}, who show for concave responses whose slope vanishes that the ratio of the optimal profit to the profit at the limit is unbounded as the critical ratio tends to one. For exponential demand with $\alpha=0.5$ and $\gamma=0.3$, for example, the ratio is $0.153$ against $\gamma^2=0.09$. The laws are stated for positive feedback. With negative feedback the linear response must keep demand nonnegative, which shrinks the ratio, and Section~\ref{sec:EC-laws} quantifies by how much. Integer lot sizes change the picture again, as Section~\ref{sec:EC-lots} shows: feedback that is small relative to the lot is harmless, larger positive feedback creates several equilibria, of which retraining from below selects the worst, and negative feedback can destroy the equilibrium altogether.

\section{Pricing the Feedback: Dual-Corrected Retraining}\label{sec:corr}

The retraining loop ignores one term of the gradient of the real cost. Since $R(x)=G(x,x)$, we have $\nabla R(x)=\nabla_1G(x,x)+\nabla_2G(x,x)$, and by Lemma~\ref{lem:smooth} the second term is $g(x)=\Gamma\tp\EE[l+\pi(x,\omega+\Gamma x)]$, the feedback price at the \emph{deployed} decision. Algorithm~\ref{alg:dc} adds this term, frozen at the deployed decision, to the training objective.

\begin{algorithm}[t]
\caption{Dual-corrected retraining}\label{alg:dc}
\begin{algorithmic}[1]
\Require initial rule $x_0$; estimate $\hat\Gamma$; step $\alpha\in(0,1]$; proximal weight $\tau\ge0$
\For{$t=0,1,2,\dots$}
\State deploy $x_t$ and collect demands $\xi_{i}$, $i=1,\dots,N$, generated under $x_t$
\State solve the recourse problems at $(x_t(z_i),\xi_i)$ and record duals $\pi_i$
\State $\hat x\gets\argmin_{u\in\cX}\ \frac1N\sum_i\bigl[F(u(z_i),\xi_i)+\ip{\hat\Gamma\tp(l+\pi_i)}{u(z_i)}\bigr]+\frac\tau2\norm{u-x_t}^2$
\State $x_{t+1}\gets x_t+\alpha(\hat x-x_t)$
\EndFor
\end{algorithmic}
\end{algorithm}

For rules that are affine in parameters, step 4 changes only the first-stage cost of scenario $i$ from $c$ to $c+\hat\Gamma\tp(l+\pi_i)$, so with $\tau=0$ the training program is the DFL linear program with modified costs, and with $\tau>0$ a convex quadratic program with the same constraints. The duals must be those of the deployed decision on the observed sample. Evaluating them at the candidate decision instead would break the gradient identity on which the next result rests.

When the response is linear, a planner who has $\hat\Gamma$ can also substitute it into the training program, replacing $T$ by $T-\hat\Gamma$ and $c$ by $c+\hat\Gamma\tp l$ after removing the modeled response from the observed demand. This is the plug-in approach of \citet{miller2021}, and with $\hat\Gamma=\Gamma$ it returns the real optimum from a single program. Retrained with a misspecified $\hat\Gamma$, the plug-in program has the same stationarity condition at a fixed point as Algorithm~\ref{alg:dc}, the gradient of the historical cost plus $\hat\Gamma\tp\EE[l+\pi(x,\omega+\Gamma x)]$, so the two methods share their equilibria, and what a wrong $\hat\Gamma$ costs is a property of $\hat\Gamma$ and not of either method. With a known linear $\Gamma$, then, the correction needs more programs than substitution; it differs in form. The dual correction is the alternative for a planner who cannot or prefers not to alter the constraint matrix: it changes only cost coefficients, so the feasible set and whatever structure the solver exploits stay as they are even when $\hat\Gamma$ is dense, and it uses the response only through its derivative at the deployed decision. Section~\ref{sec:results} compares the two on the case study.

\begin{theorem}[Descent]\label{thm:sca}
Let Assumptions~\ref{ass:recourse}--\ref{ass:noise}(b) hold without context, $X$ closed and convex, $\hat\Gamma=\Gamma$, and let $G(\cdot,v)$ be $m$-strongly convex for every $v$ with $m\ge0$ and $m+\tau>0$. With $L=\norm{\Gamma-T}^2L_\Phi$ and $d_t=\hat x-x_t$, the population version of Algorithm~\ref{alg:dc} satisfies
\[
R(x_{t+1})\le R(x_t)-\alpha\bigl(m+\tau-\tfrac{\alpha L}{2}\bigr)\norm{d_t}^2 .
\]
Its fixed points are exactly the minimizers of $R$ over $X$, and for $\alpha\le1$ with $\alpha<2(m+\tau)/L$ every limit point is a real optimum. This holds whether or not uncorrected retraining converges.
\end{theorem}

The proof rests on gradient consistency: the surrogate $u\mapsto G(u,x)+\ip{g(x)}{u}+\frac\tau2\norm{u-x}^2$ has the same gradient as $R$ at $u=x$, which is the descent argument of successive convex approximation \citep{scutari2014}. The proximal term removes the need for strong convexity of $G(\cdot,v)$, which fails when the density of $\omega$ vanishes on part of the relevant range; with $\tau>L/2$ the full step is a descent step even when $m=0$. The theorem concerns the population iteration. On a finite sample the corrected map can jump where a decision crosses an observed demand, and in small examples the damped iteration then converges to a point that is not a fixed point, at a cost above the sample optimum that shrinks with the weight of one observation. In random multi-product instances in which the spectral radius of $J$ exceeds one, uncorrected retraining diverges while the corrected iteration still reaches the real optimum, as the checks reported in Section~\ref{sec:EC-verif} confirm.

The correction needs $\Gamma$. If the deployed rule and the baseline demand are both linear in the context, $\Gamma$ is not identified from the planner's own data, which is the incomplete-learning phenomenon familiar from dynamic pricing; \citet{lee2012} note that in the newsvendor loop, too, the data that the decisions generate need not reveal the dependence. Kinks in the rule, which constrained programs produce naturally, identify it as in a regression kink design \citep{card2015}, and small randomized perturbations of the decision identify it without any model of the baseline. In this paper we treat $\Gamma$ as calibrated externally and measure what misspecifying it costs; Section~\ref{sec:disc} reports our attempt to learn it online in the case study.

\section{Computational Study}\label{sec:comp}

Synthetic instances check the theory where it can be computed exactly, and a case with real baseline demand shows its mechanisms at work.

\subsection{Verification on Synthetic Instances}\label{sec:verif}

A script checks every constant, example and counterexample of Sections~\ref{sec:eval} to \ref{sec:corr} in 30 tests that run in about one minute; Section~\ref{sec:EC-verif} lists those the paper cites, and we also recomputed the counterexamples in exact arithmetic.

\subsection{Case Study: Bicycle Allocation in San Francisco}\label{sec:case}

\emph{Data.} We use the public San Francisco Bay Area Bike Share data from August 2013 to August 2015, restricted, as in \citet{homem2026}, to the 34 San Francisco stations with complete records. They have 650 docks and record 593{,}398 withdrawals over 733 days, with a fleet of 350 bicycles. At most 333 distinct bicycles are used on any day, the morning stock averages 313 bicycles and exceeds 90\% of the fleet on 48\% of the days, and stations are empty during 1.5\% of operating time.

\emph{Model.} Each morning the operator places $x_i\in[0,\mathrm{cap}_i]$ bicycles at station $i$, which has $\mathrm{cap}_i$ docks, subject to $\sum_ix_i\le350$ and at a positioning cost of $0.1$ per bicycle. Demand for bicycles at a station is the intraday peak of cumulative net withdrawals, and demand for docks is the corresponding trough, both computed from the trip records. A withdrawal that finds no bicycle loses a trip, valued at 1, and a return that finds no free dock costs 0.5. The result is a two-stage linear program with simple recourse. Rules are affine in the context $(1,\text{business day},\text{precipitation},\text{temperature})$, one per station, and every method is trained by solving a single linear program over all training days, whose formulation Section~\ref{sec:EC-case} gives.

\emph{Feedback.} Placing more bicycles at a station raises its peak demand: $\xi_i=\omega_i+\gamma_i(x_i-\bar x_i)$, where $\omega_i$ is the observed peak and $\bar x_i$ the historical mean morning stock. Each induced trip is worth 1 if it is served, so the cost has a revenue term in demand. To calibrate $\gamma_i$ we combine the estimate of \citet{kabra2020} for Paris, where a $10\%$ increase in bike availability raises ridership by about $12\%$, an elasticity of $1.2$, with the relation between morning stock and availability in the station status data. A regression of availability on the morning stock, instrumented with the previous evening's stock, puts that relation at $0.00137$ availability per bicycle. The instrument is nearly the regressor itself and the estimate is close to least squares, so we read it as a descriptive slope. The calibrated feedback is weak, $0.040$ additional trips per additional bicycle on average and between $0.010$ and $0.114$ across stations, because San Francisco stations are rarely empty. Besides the calibrated feedback we run multiples $0$, $0.5$, $1.5$ and $2$ of it, all fixed before any experiment. \citet{kabra2020} attribute three fourths of their effect to fewer abandonments, which our recourse already counts as lost trips, so the calibrated feedback likely overstates the response of demand by a factor of about four. The multiple $0.25$, which keeps the remaining fourth, was added after the main experiments for that reason. A direct regression of daily withdrawals on the morning stock gives a much larger value, $0.30$ with interval $[0.11,0.49]$, but it is not causal. The morning stock repeats the previous evening's with correlation $0.98$, only $3.9\%$ of station-days change by two bicycles or more overnight, and the effect also appears on days without stockouts, when availability cannot act. We therefore use $0.30$ only to define a \emph{stress} scenario, with the feedback rescaled to that mean. It was declared before any comparison of methods, and we report it as an upper bound that the data do not identify.

\emph{Methods.} We compare seven kinds of rules. (i) DFL is the affine rule that minimizes the historical cost. (ii) The mean forecast is a per-station linear regression of the peak on the context, used directly as the stock, which is what the deterministic program returns when no capacity binds; it is clipped to the docks and scaled down to the fleet when needed. (iii) The quantile forecast shifts the same regression by the empirical $0.9$ quantile of its residuals, the newsvendor ratio $(1-0.1)/1$. (iv) Dual-corrected retraining follows Algorithm~\ref{alg:dc} with step $\alpha=0.5$ and no proximal term, using the exact $\Gamma$, $\Gamma$ misspecified by $-30\%$ and by $+30\%$, or a pooled $\Gamma$ equal to the mean feedback at every station. (v) The real optimum within the affine class is obtained by substituting the response into the program. (vi) The plug-in program substitutes the same misspecified or pooled $\hat\Gamma$ instead, once on the historical data and then at every retraining round. (vii) The SAA rule is the empirical-residual sample average approximation of \citet{kannan2025}: on each day it adds the residuals of the peak and trough regressions on the training days to their predictions and solves the resulting stochastic program, fleet included, as Section~\ref{sec:EC-nb4} describes.

\emph{Protocol.} We draw 10 random 80/20 splits of the days. For each method, split and scenario, retraining runs on the training days until the largest change of a training decision falls below $0.001$ bicycles, or for at most 30 rounds, starting from data generated by the historical stock. We report the \emph{backtest}, which is the cost of the first-round rule on the historical test days, and the \emph{equilibrium} cost, which is the real cost of the final rule on the test days. The loss is the equilibrium cost minus that of the real optimum, in trips per day, and intervals are $t$-based 95\% intervals over splits. Pairs of splits share 80\% of their training days on average, so these intervals understate the uncertainty. The correction of \citet{nadeau2003} for resampled splits widens them by a factor of $1.87$; with it the DFL loss remains significant from $1\times$ upward, with interval $[0.085,0.443]$ at the calibrated feedback. Gurobi solved all 6{,}019 linear programs of the main experiments in 2 hours and 21 minutes, without failures.

\subsection{Results}\label{sec:results}

\begin{table}[t]
\TABLE
{Loss Relative to the Real Optimum at Each Method's Equilibrium (Trips per Day)\label{tab:main}}
{\small\begin{tabular}{@{}l@{\hspace{6pt}}c@{\hspace{6pt}}c@{\hspace{6pt}}ccc@{\hspace{8pt}}cccc@{}}
\toprule
& \multicolumn{2}{c}{DFL} & \multicolumn{3}{c}{Forecast-based} & \multicolumn{4}{c}{Dual-corrected, $\Gamma$ used}\\
\cmidrule(lr){2-3}\cmidrule(lr){4-6}\cmidrule(l){7-10}
Feedback & Loss [95\% CI] & \% & Quantile & Mean & SAA & Exact & $-30\%$ & $+30\%$ & Pooled\\
\midrule
\multicolumn{10}{@{}l}{\emph{Peak demand model (main)}}\\
$0$ & $0$ & $0$ & $5.59$ & $12.69$ & $0.49$ & $0$ & $0$ & $0$ & $0$\\
$0.25\times$ & $0.011$ $[-0.018,0.040]$ & $0.01$ & $5.22$ & $13.40$ & $0.41$ & $0.000$ & $0.000$ & $0.005$ & $0.017$\\
$0.5\times$ & $0.038$ $[-0.005,0.081]$ & $0.04$ & $4.86$ & $14.13$ & $0.33$ & $0.001$ & $-0.010$ & $0.023$ & $0.004$\\
$1\times$ & $0.264$ $[0.168,0.359]$ & $0.30$ & $4.29$ & $15.83$ & $0.35$ & $-0.002$ & $0.009$ & $0.106$ & $0.099$\\
$1.5\times$ & $0.787$ $[0.622,0.953]$ & $0.90$ & $3.98$ & $17.88$ & $0.65$ & $-0.005$ & $0.069$ & $0.152$ & $0.333$\\
$2\times$ & $1.744$ $[1.546,1.942]$ & $1.96$ & $4.07$ & $20.45$ & $1.36$ & $0.000$ & $0.245$ & $0.127$ & $0.599$\\
Stress & $25.50$ $[24.27,26.73]$ & $25.6$ & $13.82$ & $61.02$ & $21.86$ & $0.001$ & $0.395$ & $0.194$ & $8.02$\\
\midrule
\multicolumn{9}{@{}l}{\emph{Daily net demand model (robustness)}}\\
$1\times$ & $0.703$ $[0.544,0.862]$ & $1.60$ & $1.10$ & $27.89$ & -- & $0.000$ & $0.082$ & $0.212$ & $0.203$\\
Stress & $60.07$ $[59.34,60.80]$ & $89.6$ & $54.01$ & $105.46$ & -- & $0.003$ & $1.867$ & $0.349$ & $20.74$\\
\bottomrule
\end{tabular}}
{\emph{Notes.} Means over 10 random 80/20 splits of 733 days. ``\%'' is the DFL loss as a percentage of the controllable cost of the real optimum. Feedback multiples refer to the calibrated feedback (mean $0.040$ trips per bicycle); the stress scenario has mean $0.30$. The real optimum is fitted on the training days, so a rule can do slightly better on the test days, which explains the small negative values. The $0.25\times$ scenario and the SAA rule were run after the main experiments; the SAA rule was not run on the net demand model.}
\end{table}

\begin{figure}[!tb]
\FIGURE
{\includegraphics[width=\textwidth]{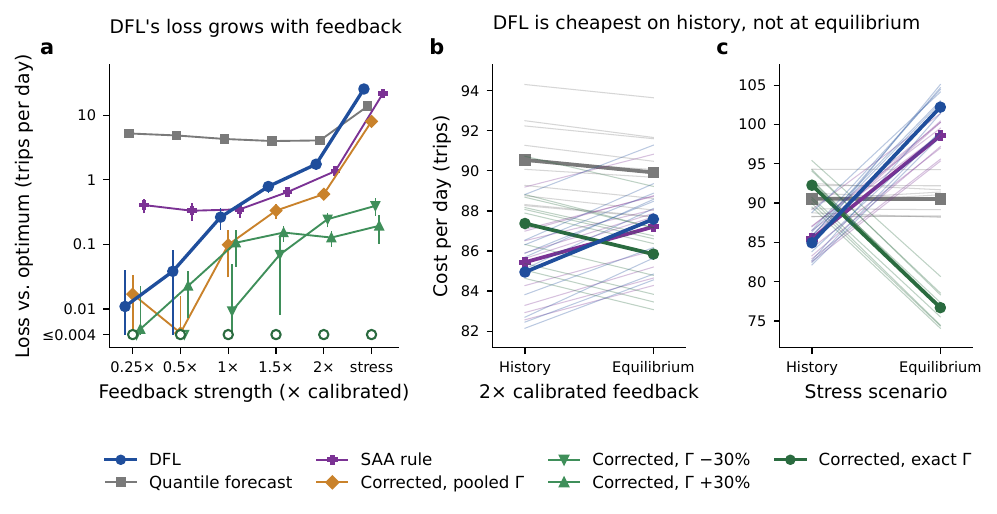}}
{Losses and Rankings in the Bike-Share Case\label{fig:bike}}
{(a) Loss of each method's equilibrium relative to the real optimum, log scale; markers are means over 10 splits and bars 95\% intervals; means at or below $0.004$, including the exact correction in all scenarios, are drawn as open markers at that floor. (b, c) Cost per test day of the rule trained on historical data, evaluated on historical data (``History''), and of the equilibrium rule under feedback (``Equilibrium''); thin lines are splits, bold lines means.}
\end{figure}

\emph{Backtests and equilibria rank methods differently.} Panels (b) and (c) of Figure~\ref{fig:bike} tell the central story of the case. DFL has the lowest backtest cost in 49 of the 50 split-scenario combinations of the main experiments with positive feedback, the exception being one split at $0.5\times$, and yet it is the best method at equilibrium in none of them. Two qualifications apply. The backtest of DFL and of the forecast-based rules does not depend on the feedback, so against them the 50 combinations amount to 10 comparisons. And the methods that overtake DFL at equilibrium in every combination are the corrected ones, which are given $\Gamma$. Rules that ignore the feedback overtake it only at stronger feedback. The backtest cost of the SAA rule exceeds that of DFL in every split, by $0.49$ trips per day on average and by at least $0.22$, yet its equilibrium is cheaper in 3 of 10 splits at $1\times$, in 7 at $1.5\times$ and in all 10 at $2\times$, where the saving is $0.38$ trips per day with interval $[0.25,0.51]$, or $[0.13,0.63]$ with the correction for overlapping splits. Under stress the quantile forecast overtakes both. The quantile forecast loses the backtest to DFL by $5.59$ trips per day, with a range of $4.76$ to $6.30$ over splits, and beats DFL at equilibrium by $11.68$, with a range of $9.87$ to $14.02$, in all 10 splits. Corollary~\ref{cor:halfspace} suggests why, although it is a local statement and the bias of the quantile forecast is not small. The quantile forecast is biased toward larger stocks, which is the direction the feedback rewards: in a rerun of the first split under stress, its equilibrium places 320 bicycles on average, against 265 for DFL and 350 for the real optimum. Under stress the reward exceeds the cost of the bias. With feedback of $2\times$ or less the quantile forecast loses both evaluations, because its bias, in the language of Proposition~\ref{prop:nv}, points the right way but overshoots. The SAA rule moves the same way without overshooting: averaged over splits it places 298 bicycles at $1\times$ and 297 at $2\times$, against 290 and 288 for DFL and 309 and 337 for the real optimum.

\emph{The loss grows at least quadratically with the feedback, and is small at the calibrated strength.} Table~\ref{tab:main} reports the losses. At the calibrated feedback DFL loses $0.264$ trips per day, $0.30\%$ of the controllable cost. Proposition~\ref{prop:quad} predicts quadratic growth for smooth demand. The log-log slope between $2\times$ and the stress scenario is $2.03$, ranging from $1.84$ to $2.17$ over splits, and a fit through the four largest scenarios gives $2.22$. Between $1\times$ and $2\times$ the slope is steeper, $2.93$ on average and above $2.2$ in every split, so in the calibrated range the loss grows faster than the square. The proposition assumes a smooth density, whereas demand here is integer valued and the training program piecewise linear, and we have no prediction for the exponent in that case. At $0.25\times$ the loss is $0.011$ trips per day, with interval $[-0.018,0.040]$, which is not distinguishable from zero, and DFL is the best method at equilibrium in 2 of the 10 splits. Retraining amplifies the loss. From the first deployment to the equilibrium it rises from $0.221$ to $0.264$ at $1\times$, from $1.495$ to $1.744$ at $2\times$, and from $18.78$ to $25.50$ under stress. DFL converged in every split and scenario, in 3 to 17 rounds.

\emph{The correction removes the loss and tolerates misspecification.} With the exact $\Gamma$, the corrected equilibrium is within numerical noise of the real optimum in every scenario. Paired by split, it improves on DFL at equilibrium by $0.266$ trips per day $[0.169,0.364]$ at the calibrated feedback, in all 10 splits, by $1.745$ at $2\times$ and by $25.5$ under stress. When $\Gamma$ is misspecified by $-30\%$ or $+30\%$, the correction still removes between $60\%$ and $99\%$ of the DFL loss, and with a pooled $\Gamma$ between $58\%$ and $69\%$. Getting the pattern of the feedback across stations right therefore matters at least as much as getting its overall level right. Theorem~\ref{thm:sca} does not cover this implementation, which runs on a sample of integer demands without a proximal term, so its convergence is an empirical matter. With feedback of $2\times$ or less the damped corrected iteration met the tolerance in every run. Under stress it did so in 9, 9, 7 and 4 of 10 splits with the exact, $-30\%$, $+30\%$ and pooled $\Gamma$; in the remaining runs the last change of a training decision was between $0.001$ and $0.086$ bicycles, and we evaluate the last round. With the full step $\alpha=1$ it met the tolerance in 39 of these 40 runs, with losses within $0.013$ trips per day of the damped ones. The plug-in program of method (vi) reaches the same losses, as Section~\ref{sec:corr} anticipates. At the calibrated feedback it loses $0.012$, $0.106$ and $0.103$ trips per day with $\hat\Gamma=0.7\Gamma$, $1.3\Gamma$ and the pooled feedback, against $0.009$, $0.106$ and $0.099$ for the dual correction. Section~\ref{sec:EC-nb4} reports both methods in every scenario.

\emph{Binding fleet.} The DFL equilibrium never fills the fleet. Under stress, the real optimum and the exact correction fill it on $99.8\%$ of test days, so DFL leaves bicycles idle because it does not see that bicycles generate trips. On the days when the fleet binds, the mean norm of the price projected on the active face is $0.77$, against $1.66$ for the full price, which means that Proposition~\ref{prop:face} cuts the relevant price roughly in half. With feedback of $2\times$ or less the optimum does not fill the fleet either, and the face result is not needed.

\emph{Robustness.} The bottom panel of Table~\ref{tab:main} replaces peaks with a daily net demand, withdrawals minus returns, in the spirit of \citet{homem2026} and with the same costs and recourse; their model estimates net demand from trip proportions and has a rebalancing second stage. The DFL loss is larger there, $0.703$ trips per day at the calibrated feedback, or $1.60\%$ of the controllable cost, and $60.07$ under stress. The exact correction removes it, the misspecified ones remove between $70\%$ and $99\%$ of it, and the quantile forecast again beats DFL at equilibrium under stress in every split.

\emph{Computational cost.} Each training round is one linear program with 39{,}984 variables and 80{,}282 constraints over 586 training days, and Gurobi solved it in about 1.4 seconds for DFL and for the corrected method alike, since the correction changes only cost coefficients. The damped corrected iteration needs more rounds, 13.2 on average at the calibrated feedback against 4.2 for DFL, and 27.5 against 14.8 under stress, so a corrected equilibrium took about 21 seconds per split instead of 8 at the calibrated feedback. Individual values depend on the solver, because the DFL training programs have several optimal rules. With HiGHS the loss at the calibrated feedback changes by up to $0.044$ trips per day in 4 of 10 splits, where the two solvers return different first-round rules with the same training cost, and its mean moves from $0.264$ to $0.256$. Unlike the correction, the plug-in program changes the constraint matrix. With spillovers between nearby stations $\Gamma$ is dense, and the substituted program then has $7.0$ times as many nonzeros as the corrected one and took $11$ times as long to solve. The two methods reached the same equilibria; at $1\times$ and $2\times$ the correction got there in less time on average, and ignoring the spillovers was worse than not correcting at all. Section~\ref{sec:EC-spill} gives the details.

\subsection{Evaluating Rules Before Deploying Them}\label{sec:bracketcase}

Theorem~\ref{thm:sandwich} offers a planner more than an explanation. Having deployed DFL, the planner may wonder whether another rule would do better, and the bracket answers that question from the data that DFL's equilibrium generates, the recourse duals and an estimate of $\Gamma$, without deploying the other rule. We computed the bracket on the test days of every split for five rules, namely the real optimum, the two corrected methods and the two forecasts, each at its own equilibrium and for every feedback strength. Under the bike-share costs the dual term takes a simple form, because the marginal value of an induced trip is $-1$ when the station has a bicycle for it and $0$ otherwise. The design was fixed before the run, and Section~\ref{sec:EC-bracket} gives the formulas. A planner who has $\hat\Gamma$ could also compute the counterfactual cost of $x$ directly, by solving the recourse problems at the modeled demand; by convexity that value lies inside the bracket, whose lower bound is cheaper because it reuses the duals of the backtest. Neither protects against an error in $\hat\Gamma$, which is what the last three columns of Table~\ref{tab:bracket} measure.

\begin{table}[t]
\TABLE
{The Dual Bracket of $R(x)-R(x_S)$ Computed from Data Generated by the DFL Equilibrium (Trips per Day)\label{tab:bracket}}
{\footnotesize\begin{tabular}{@{}llcccccc@{}}
\toprule
& & & & & \multicolumn{3}{c}{Correct sign, misspecified $\hat\Gamma$}\\
\cmidrule(l){6-8}
Feedback & Rule $x$ & Backtest deficit & Bracket, exact $\Gamma$ & Real difference & $-30\%$ & $+30\%$ & Pooled\\
\midrule
$1\times$ & Real optimum & $0.561$ & $[-0.265,-0.262]$ & $-0.264$ & 6 & 10 & 7\\
 & Corrected, pooled $\Gamma$ & $0.431$ & $[-0.166,-0.163]$ & $-0.165$ & 7 & 8 & 8\\
 & Quantile forecast & $5.893$ & $[4.024,4.030]$ & $4.027$ & 10 & 10 & 10\\
 & Mean forecast & $13.687$ & $[15.529,15.600]$ & $15.563$ & 10 & 10 & 10\\
\midrule
$2\times$ & Real optimum & $2.875$ & $[-1.758,-1.727]$ & $-1.744$ & 10 & 10 & 10\\
 & Corrected, pooled $\Gamma$ & $2.260$ & $[-1.152,-1.129]$ & $-1.145$ & 8 & 10 & 10\\
 & Quantile forecast & $6.258$ & $[2.317,2.341]$ & $2.328$ & 10 & 10 & 10\\
 & Mean forecast & $14.813$ & $[18.548,18.862]$ & $18.701$ & 10 & 10 & 10\\
\midrule
Stress & Real optimum & $9.867$ & $[-25.70,-25.21]$ & $-25.50$ & 10 & 10 & 10\\
 & Corrected, pooled $\Gamma$ & $5.315$ & $[-17.60,-17.28]$ & $-17.48$ & 10 & 10 & 10\\
 & Quantile forecast & $9.475$ & $[-11.95,-11.38]$ & $-11.68$ & 10 & 10 & 10\\
 & Mean forecast & $20.909$ & $[33.10,37.74]$ & $35.52$ & 10 & 10 & 10\\
\bottomrule
\end{tabular}}
{\emph{Notes.} Means over 10 splits, computed on the test days with the demand generated by the DFL equilibrium. A negative real difference means that $x$ beats DFL at equilibrium. The backtest deficit is the historical cost of $x$ minus that of DFL on the same data; a positive value means that the backtest favors DFL. The bracket lists the mean lower and upper bounds. The last three columns count the splits, out of 10, in which a bracket computed with $\hat\Gamma=0.7\Gamma$, $1.3\Gamma$ or the pooled feedback has both bounds on the correct side of zero.}
\end{table}

With the exact $\Gamma$ the bracket contains the real difference in every comparison, as Theorem~\ref{thm:sandwich} guarantees, and what the case adds is how narrow it is: its median width was $0.7\%$ of the real difference at the calibrated feedback and $2.4\%$ under stress. It therefore settled the sign of every comparison, and it did so precisely where the backtest could not. A competing rule beat DFL at equilibrium in 150 of the 250 comparisons, and in 148 of these the backtest computed on the same data favored DFL. Read from the side of the optimum, the bracket is an estimate of DFL's own loss obtained from DFL's own data.

The bracket is only as good as the estimate of $\Gamma$ that enters it, and the case shows why. The advantage of a rule over DFL is the difference between its historical deficit and the dual-weighted response, two quantities larger than the advantage itself. At the calibrated feedback the deficit of the real optimum is twice its advantage, so an error in $\Gamma$, which moves only the response term, is amplified in the difference. With $\Gamma$ underestimated by $30\%$, the estimated advantage of the optimum is close to zero and has the wrong sign in 4 of 10 splits; with $\Gamma$ overestimated by $30\%$, it more than doubles. Under stress, where the response term dominates, the same errors move the estimate by about $40\%$ in either direction. The sign is more robust than the size. Over all scenarios and rules, a bracket computed with a misspecified $\Gamma$ certified the correct sign in $86\%$ of the comparisons with $\hat\Gamma=0.7\Gamma$, $96\%$ with $1.3\Gamma$ and $94\%$ with the pooled feedback. These shares include the two forecasts, whose sign is never in doubt; for the other three rules they are $76\%$, $94\%$ and $90\%$, and at the calibrated feedback $63\%$, $93\%$ and $73\%$. None of the 57 wrong certificates occurred under stress, and 55 of them came from feedback of $1.5\times$ or less, where the advantages at stake are below one trip per day. The bracket thus tells a planner reliably which rule to deploy when the feedback matters, and how much the change is worth only when $\Gamma$ is known well.

\section{Limitations and Extensions}\label{sec:disc}

\emph{The size of the effect.} In the San Francisco case the calibrated feedback is weak, and the loss is $0.3\%$ to $1.6\%$ of the controllable cost, depending on the demand model. Large losses appear only in the stress scenario, whose feedback the data do not identify. The case therefore shows that the predicted mechanisms appear with real baseline demand and a binding fleet; it does not show that the loss is large in this system. Systems in which availability is scarcer, such as those with stations that are often empty, would have stronger feedback. In the other direction, the calibrated feedback likely overstates the response of demand, and with the fourth of the published effect that is such a response the loss is not distinguishable from zero. The elasticity also refers to daily trips, whereas our demand is the intraday peak of net withdrawals, which averages $6.2$ per station against $23.8$ daily withdrawals, and a diagonal $\Gamma$ ignores that a trip induced at one station is a return at another.

\emph{Knowing $\Gamma$.} The correction and the bracket both need an estimate of the feedback, and the misspecification results above show how precise it must be. We could not estimate it causally from the operator's own data, because the operator rarely moves bicycles overnight. We also ran the online version of the correction, using randomized perturbations of the decision as an instrument, over 5{,}000 simulated days and 50 paths. At this signal-to-noise ratio the instrument did not learn $\gamma$: after 5{,}000 days the relative error of the estimate was $4.8$ at the calibrated feedback and $0.9$ under stress, and the policy lost more than uncorrected DFL. The repository documents the design, a variant that shrinks the estimate toward zero, and the cumulative losses. Our design kept decisions two bicycles away from the bounds and used integer peaks, so even the policy that knows $\Gamma$ had almost linear regret, and the experiment does not test a regret rate. In practice, $\Gamma$ is best calibrated from designed experiments or external studies.

\emph{Modeling assumptions.} We assume a linear response of demand to the deployed decision, additive and without memory, and retraining on the data of the last deployment only. With the pooled history the equilibria are the same and the iteration becomes a stochastic approximation with step $1/k$, the case that \citet{lee2012} analyze for the newsvendor. The sandwich holds for any response, but the order law, the loss laws and the correction use linearity. The order law is local and needs a regular equilibrium. Primitive conditions for regularity in point-forecast classes of general two-stage programs remain open, and so does the degenerate case of Section~\ref{sec:face}. The correction assumes a training problem that is convex in the decision. For nonconvex classes the proximal surrogate remains gradient consistent, so with $\tau$ above the weak-convexity modulus $\nu$ the descent inequality of Theorem~\ref{thm:sca} holds with $m$ replaced by $-\nu$, but its limit points are only stationary points of $R$.

\section{Conclusion}\label{sec:conc}

When decision-focused learning is retrained on data that its own decisions generated and converges, it settles at an equilibrium that is in general not optimal and that a backtest cannot evaluate. In two-stage linear programs, the recourse duals supply what the backtest lacks: a two-sided bracket on the real cost difference between rules, a feedback price that governs both the ranking of methods at equilibrium and the size of the loss, and a correction that changes only the first-stage costs of the training program. Backtests rank methods by the square of their biases, whereas equilibria rank them by the biases themselves, amplified by the retraining loop, and this is why the method that wins the backtest need not win in operation. The San Francisco study illustrates these effects with real baseline demand and an imposed feedback. It also shows that their size depends on the strength of the feedback, which planners should measure before deciding how much to correct, and that once the feedback is known the dual bracket tells them, from their own data, which rule to deploy.

\bibliographystyle{plainnat}
\bibliography{paper}

\ECSwitch
\ECHead{Online Supplement: Proofs and Computational Details}

\noindent Numbering with the prefix EC refers to this supplement; all other numbers refer to the main paper. The software repository holds the code that checks every numerical statement of this supplement and produces the results of Section~\ref{sec:comp}: the data-processing, experiment and bracket modules, five notebooks that run on Google Colab with Gurobi (and HiGHS as a fallback), the verification script, the raw result files of every split, scenario and method, and the script that produces the tables and Figure~\ref{fig:bike}. The data are not redistributed; the repository explains how to download them from Kaggle. Together the five notebooks solved 14{,}660 linear and 1{,}201 quadratic programs.

\section{Proofs for Sections~\ref{sec:model} and \ref{sec:eval}}\label{sec:EC-eval}

\subsection{Lemma~\ref{lem:smooth}}\label{sec:EC-smooth}

\begin{proof}{Proof of Lemma~\ref{lem:smooth}.}
By linear programming duality, $Q(x,\xi)=\max_{\pi\in\Pi}\pi\tp(\xi-Tx)=\varphi(\xi-Tx)$, and a polytope attains the maximum at a vertex. Hence $\varphi$ is finite, convex, positively homogeneous and $\dual$-Lipschitz, it is differentiable outside the finite union $\mathcal N$ of hyperplanes $\{h:(\pi_j-\pi_k)\tp h=0\}$, and $\pi(h)=\pi_{k(h)}$ with $k(h)=\min\{k:\pi_k\tp h=\varphi(h)\}$ is a Borel selection of $\partial\varphi$. These properties pass to $\Phi_z$. Under Assumption~\ref{ass:noise}(a), $\PP(\omega+h\in\mathcal N\mid z)=0$, so the difference quotients $t^{-1}[\varphi(\omega+h+tu)-\varphi(\omega+h)]$, bounded by $\dual\norm u$, converge almost surely to $\pi(\omega+h)\tp u$ for any selection; by dominated convergence the directional derivative of $\Phi_z$ is $\EE[\pi(\omega+h)\mid z]\tp u$, linear in $u$, and a convex function with linear directional derivatives on an open set is continuously differentiable there. Under Assumption~\ref{ass:noise}(b), let $C_k=\{h:k(h)=k\}$; then $\nabla\Phi_z(h)=\sum_k\pi_k\int\mathbf 1_{C_k}(w)f_z(w-h)\,dw$. For $f\in W^{1,1}(\RR^m)$, $\norm{f(\cdot-u)-f+u\tp\nabla f}_{L^1}=o(\norm u)$, which holds for smooth compactly supported $f$ by the integral form of the mean value theorem and extends by density. Pairing with the bounded functions $\mathbf 1_{C_k}$ shows that $\nabla\Phi_z$ is differentiable with continuous derivative $-\sum_k\pi_k\int_{C_k}\nabla f_z(w-h)\tp\,dw$, whose norm is at most $\dual\norm{\nabla f_z}_{L^1}$.\Halmos
\end{proof}

\subsection{Corollary~\ref{cor:bracket}}

\begin{proof}{Proof of Corollary~\ref{cor:bracket}.}
Theorem~\ref{thm:sandwich} with $v=x_S$ gives $\ell^-(x)\le R(x_S)-R(x)\le\ell^+(x)$; taking suprema over $\cX$ gives the bracket. Since $\lvert\EE\ip{\pi}{\Delta\xi}\rvert\le\dual\EE\norm{\Delta\xi}$ and $\Delta\xi=\Gamma(x(z)-x_S(z))$, the condition of the certificate gives $\ell^+(x)\le0$ for all $x$.\Halmos
\end{proof}

\subsection{Lemma~\ref{lem:jac}, Theorem~\ref{thm:order} and Corollary~\ref{cor:halfspace}}

\begin{proof}{Proof of Lemma~\ref{lem:jac}.}
Since $\Theta$ is open, $\nabla_1\rho(\theta_S,\theta_S)=0$. The implicit function theorem applied to $\nabla_1\rho(\theta,\vartheta)=0$ gives a continuously differentiable $\beta$ with $KJ+C=0$, and positive definiteness of $\nabla^2_{11}\rho$ near the point makes $\beta(\vartheta)$ the unique local minimizer, which is the global one when $\rho(\cdot,\vartheta)$ is convex. The chain rule gives $\nabla r(\theta_S)=\nabla_1\rho+\nabla_2\rho=g_\theta$. By \eqref{eq:Gphi}, $\rho(\theta_S,\vartheta)=\EE[c\tp x_S(z)+\Phi_z(\Gamma x_\vartheta(z)-Tx_S(z))]$; Lemma~\ref{lem:smooth} and the Lipschitz condition allow differentiation under the expectation, which gives \eqref{eq:gtheta}.\Halmos
\end{proof}

Let $r_0$ be the radius of $\mathbb B$, $\Lambda_\beta$ the Lipschitz constant of $D\beta$ on $\mathbb B$, $\kappa=\norm{(I-J)^{-1}}$, $L_R$ the Lipschitz constant of $\nabla r$, and $\bar b$, $\Lambda_b$ a bound and a Lipschitz constant of $b$. The constants of Theorem~\ref{thm:order} are
\begin{equation}\label{eq:EC-constants}
\begin{aligned}
\varepsilon_0&=\min\Bigl\{\frac{r_0}{2\kappa\bar b},\ \frac{1}{4\kappa^2\Lambda_\beta\bar b+2\kappa\Lambda_b}\Bigr\},\qquad C_1=2\kappa^2\bar b(\Lambda_b+\kappa\Lambda_\beta\bar b),\\
C_2&=2\kappa^2\bar b\bigl[\norm{g_\theta}(\Lambda_b+\kappa\Lambda_\beta\bar b)+L_R\bar b\bigr].
\end{aligned}
\end{equation}

\begin{proof}{Proof of Theorem~\ref{thm:order}.}
Write $u=\theta-\theta_S$ and $e(u)=\beta(\theta_S+u)-\beta(\theta_S)-Ju$. The Lipschitz derivative gives $\norm{e(u)}\le\frac{\Lambda_\beta}2\norm u^2$ and $\norm{e(u)-e(u')}\le\Lambda_\beta\max\{\norm u,\norm{u'}\}\norm{u-u'}$. The equilibrium equation $\theta=\beta(\theta)+\varepsilon b(\theta)$ is equivalent to $u=\mathcal T(u):=(I-J)^{-1}[e(u)+\varepsilon b(\theta_S+u)]$. Let $\eta=2\kappa\bar b\lvert\varepsilon\rvert\le r_0$. For $\norm u\le\eta$, $\norm{\mathcal T(u)}\le\kappa[\frac{\Lambda_\beta}2\eta^2+\lvert\varepsilon\rvert\bar b]\le\eta$ because $\lvert\varepsilon\rvert\le1/(2\kappa^2\Lambda_\beta\bar b)$, and $\norm{\mathcal T(u)-\mathcal T(u')}\le\kappa(\Lambda_\beta\eta+\lvert\varepsilon\rvert\Lambda_b)\norm{u-u'}\le\frac12\norm{u-u'}$ by the definition of $\varepsilon_0$. The Banach fixed-point theorem gives existence and uniqueness in the ball of radius $\eta$. Uniqueness extends to the ball of radius $\min\{r_0,1/(\kappa\Lambda_\beta)\}$, because a fixed point $u$ in that ball satisfies $\norm u\le\kappa\frac{\Lambda_\beta}2\norm u^2+\kappa\lvert\varepsilon\rvert\bar b\le\frac12\norm u+\kappa\lvert\varepsilon\rvert\bar b$ and hence $\norm u\le\eta$. The fixed point satisfies $\norm{u-\varepsilon(I-J)^{-1}b(\theta_S)}\le\kappa[\frac{\Lambda_\beta}2\eta^2+\lvert\varepsilon\rvert\Lambda_b\eta]=C_1\varepsilon^2$, which is (a). For (b), $\lvert r(\theta_S+u)-r(\theta_S)-\ip{\nabla r(\theta_S)}{u}\rvert\le\frac{L_R}2\eta^2$, and replacing $u$ by its first-order approximation costs at most $\norm{g_\theta}C_1\varepsilon^2$; finally $\ip{g_\theta}{(I-J)^{-1}b}=\ip{p_S}{b}$. For (c), $\nabla_1\rho(\beta(\vartheta),\vartheta)=0$ and a second-order Taylor expansion along the segment gives both bounds.\Halmos
\end{proof}

Corollary~\ref{cor:halfspace} follows from parts (b) and (c): if $s<0$ and $\varepsilon<\lvert s\rvert/C_2$, then $r(\theta(\varepsilon))-r(\theta_S)\le\varepsilon s+C_2\varepsilon^2<0$; and $p_S=0$ if and only if $g_\theta=0$, because $I-J$ is invertible.

\subsection{Proposition~\ref{prop:face} and Degenerate Multipliers}\label{sec:EC-face}

\begin{proof}{Proof of Proposition~\ref{prop:face}.}
Write points of the affine hull of the face as $x_S+Zu$ and let $\phi(u;v,\varepsilon)=G(x_S+Zu,v)-\varepsilon\tilde b\tp Zu$. The KKT conditions give $\nabla_1G(x_S,x_S)=-E_A\tp\lambda_A$, so $\nabla_u\phi(0;x_S,0)=0$ and $\nabla^2_{uu}\phi(0;x_S,0)=K_F\succ0$. The implicit function theorem gives a $C^2$ map $u(v,\varepsilon)$ with $\nabla_u\phi(u(v,\varepsilon);v,\varepsilon)=0$ and $u(x_S,0)=0$. Put $\hat x=x_S+Zu(v,\varepsilon)$ and $w=\nabla_1G(\hat x,v)-\varepsilon\tilde b$. Since $Z\tp w=0$, $w=-E_A\tp\lambda$ with $\lambda=-(E_AE_A\tp)^{-1}E_Aw$, continuous in $(v,\varepsilon)$ and equal to $\lambda_A>0$ at $(x_S,0)$; the inactive constraints remain slack nearby. Thus $(\hat x,\lambda)$ satisfies the KKT conditions of the convex problem that defines $\beta_\varepsilon(v)$, and every minimizer satisfies complementary slackness with $\lambda>0$, hence lies on the face, where the objective is strictly convex near $\hat x$; so $\beta_\varepsilon(v)=\hat x$. On the face, $w\mapsto u(x_S+Zw,0)$ is the best response of $\rho_F(u,w)=G(x_S+Zu,x_S+Zw)$, with Jacobian $J_F$ at $0$ by Lemma~\ref{lem:jac}, and the competing map adds $\varepsilon b_\varepsilon(w)$ with $b_\varepsilon(w)=[u(x_S+Zw,\varepsilon)-u(x_S+Zw,0)]/\varepsilon$, continuously differentiable in $(w,\varepsilon)$, and $b_0(0)=K_F^{-1}Z\tp\tilde b$. The proof of Theorem~\ref{thm:order} uses only bounds on $b$ and its Lipschitz constant, which are uniform in small $\varepsilon$, so the equilibrium shift is $\varepsilon(I-J_F)^{-1}K_F^{-1}Z\tp\tilde b+O(\varepsilon^2)$. Finally $r_F(u)=R(x_S+Zu)$ has gradient $Z\tp[\nabla_1G+\nabla_2G](x_S,x_S)=Z\tp g$ at $0$, because $Z\tp E_A\tp=0$.\Halmos
\end{proof}

In Example~\ref{ex:capacity} with capacity $14.5833$, the total of the unconstrained equilibrium, the capacity is active at $x_S=(8.333,6.25)$ with a zero multiplier. The first-order change of the real cost per unit of $\varepsilon$ is $0$ and $2.917$ for $\tilde b=(1,1)$ and $-(1,1)$, $-0.5$ and $1.667$ for $(1,0)$ and $-(1,0)$, and $-0.417$ and $1.0$ for $(1,-1)$ and $-(1,-1)$: positively homogeneous but not linear. In the point-forecast class $x_\theta\in\argmin_{x\in X}F(x,\theta)$ of the original example, every $\theta$ with $\theta_1=6.5$ and $\theta_2\ge3.5$ yields $x_S$, and the Hessian of $\rho(\cdot,\theta_S)$ at $\theta_S=(6.5,4.5)$ has eigenvalues $0$ and $0.5$, so Assumption~\ref{ass:regular} fails in parameter space as well.

\subsection{Propositions~\ref{prop:lp} and \ref{prop:nv}}

\begin{proof}{Proof of Proposition~\ref{prop:lp}.}
By \eqref{eq:Gphi}, $\rho(x,v)=c\tp x+\Phi(\Gamma v-Tx)$, whose derivatives give $K$, $C$ and $g$; $J$ follows from Lemma~\ref{lem:jac}. In the square case $\rho(\cdot,v)$ is convex, and $x$ is a best response to $v$ if and only if $\nabla\Phi(\Gamma v-Tx)=T^{-\top}c$; strict convexity makes $\nabla\Phi$ injective, so $\Gamma v-Tx=h^\star$ with $\nabla\Phi(h^\star)=T^{-\top}c$, and $\beta(v)=T^{-1}(\Gamma v-h^\star)$. Solving $x=T^{-1}(\Gamma x-h^\star)$ gives the equilibrium, at which $\EE[\pi]=\nabla\Phi(h^\star)=T^{-\top}c$; solving $x=T^{-1}(\Gamma x-h^\star)+b$ gives the biased equilibrium.\Halmos
\end{proof}

\begin{proof}{Proof of Proposition~\ref{prop:nv}.}
Since $\min(x,W+\gamma x)=\gamma x+\min(t,W)$ with $t=(1-\gamma)x$, $R=\frac{c-p\gamma}{1-\gamma}t-p\EE\min(t,W)$, whose derivative in $t$ is $p(F_W(t)-\alpha_\gamma)$; it is nondecreasing and vanishes at $q(\alpha_\gamma)$. On data generated under $v$ the DFL best response is the $\alpha$-quantile of $W+\gamma v$, so the equilibrium net stock is $q(\alpha)$. Integrating the derivative gives the formula for $R(t_M)-R(t_S)$. For $\gamma>0$, $\alpha<\alpha_\gamma$, the integrand is negative on $[q(\alpha),q(\alpha_\gamma))$, so a method can win only with $t_M>q(\alpha)$, and then exactly when the average of $F_W-\alpha_\gamma$ over $[q(\alpha),t_M]$ is negative. The normal-fit method has net stock $\mu+\sigma z_\alpha$, so it can win only if $z_\alpha>s_\alpha=(q(\alpha)-\mu)/\sigma$. By the Cornish--Fisher expansion, $z_\alpha-s_\alpha\approx\frac{\kappa_3}6(1-z_\alpha^2)$ with $\kappa_3$ the skewness, which is positive for right skew and $\lvert z_\alpha\rvert<1$.\Halmos
\end{proof}

\section{Proofs for Section~\ref{sec:size}}\label{sec:EC-size}

\subsection{Proposition~\ref{prop:quad}}\label{sec:EC-quad}

\begin{proof}{Proof of Proposition~\ref{prop:quad}.}
(a) By Lemma~\ref{lem:smooth}, $\nabla R(x_S)=\nabla_1G(x_S,x_S)+g$, and since $x_S$ minimizes the convex function $G(\cdot,x_S)$ over $X$, $\ip{\nabla_1G(x_S,x_S)}{x^\star-x_S}\ge0$. Strong convexity at $(x_S,x^\star)$ gives $\Loss\le-\ip{\nabla R(x_S)}{x^\star-x_S}-\frac\mu2\norm\delta^2\le\ip g\delta-\frac\mu2\norm\delta^2\le\norm g^2/(2\mu)$, and at $(x^\star,x_S)$, with $\ip{\nabla R(x^\star)}{x_S-x^\star}\ge0$, it gives $\Loss\ge\frac\mu2\norm\delta^2$. If $x^\star$ lies in the affine hull of the face, $\delta=ZZ\tp\delta$, so $\ip g\delta=\ip{Z\tp g}{Z\tp\delta}$ and the same maximization gives $\norm{Z\tp g}^2/(2\mu)$. (b) The equilibrium solves $c-T\tp\nabla\Phi((\varepsilon\Gamma_0-T)x)=0$ and the optimum solves $\nabla R_\varepsilon(x)=c+\varepsilon\Gamma_0\tp l+(\varepsilon\Gamma_0-T)\tp\nabla\Phi((\varepsilon\Gamma_0-T)x)=0$. Both have solution $x_0$ and derivative $K_0\succ0$ at $\varepsilon=0$, and both are continuously differentiable when the density has integrable second derivatives, so the implicit function theorem gives two curves with $\delta=O(\varepsilon)$. Then $g=\nabla R_\varepsilon(x_S)=\varepsilon\Gamma_0\tp\tilde\pi_0+O(\varepsilon^2)$, $g=M_\varepsilon\delta+O(\norm\delta^2)$ with $M_\varepsilon=\nabla^2R_\varepsilon(x^\star)\to K_0$, and $\Loss=\frac12\delta\tp M_\varepsilon\delta+O(\norm\delta^3)=\frac12g\tp M_\varepsilon^{-1}g+O(\varepsilon^3)$.\Halmos
\end{proof}

With $X=\RR^d$, $\Loss=R^*(0)-R^*(g)-\ip{x_S}{0-g}$, the Bregman divergence of the conjugate $R^*$ from $g$ to $0$, because $R^*(0)=-R(x^\star)$ and $R^*(g)=\ip g{x_S}-R(x_S)$. Hence $\norm g^2/(2L)\le\Loss\le\norm g^2/(2\mu)$ when $\mu I\preceq\nabla^2R\preceq LI$ on all of $\RR^d$. On a two-product instance with normal demand both sides of the identity equal $0.26551192$, and the ratio of the loss to the leading term of part (b) is $1.171$, $1.082$, $1.040$ and $1.020$ for $\varepsilon=0.4$, $0.2$, $0.1$ and $0.05$.

\subsection{The Segment Version of the Lower Bound Fails}\label{sec:EC-r3}

Let $d=2$, $m=4$, $W=I$, $q=(0.1,1,0.1,0.1)$, so $Q(x,\xi)=\sum_iq_i(\xi_i-(Tx)_i)^+$. Let $w_1=(0.1,\sqrt{0.99})$, $w_0=(1,1)/\sqrt2$, $t_0=1/(2\sqrt2)$, let $A$ have rows $w_1\tp,w_0\tp,e_1\tp,e_2\tp$, and let $\omega$ have independent uniform components on $[-0.05,0.05]$, $[t_0,t_0+1]$, $[-5,5]$ and $[-5,5]$. Put $\pi^\star=(0.05,1,0.05,0.05)$, $c=A\tp\pi^\star$, $\pi^S=(0,1-t_0,0.04,0.05)$, $g=A\tp(\pi^\star-\pi^S)=(0.265,0.299749)$, $\Gamma=\pi^Sg\tp/\norm{\pi^S}^2$ and $T=A+\Gamma$. Then $c-T\tp\pi^S=0$, so $x_S=e_1$ is a DFL equilibrium; $x^\star=0$ minimizes $R$; and on the unit ball $R(x)-R(0)=h_{0.05}(w_1\tp x)+\frac12\max\{0,w_0\tp x-t_0\}^2+0.005\norm x^2$, with $h_\tau$ the Huber function. On $[x^\star,x_S]$ the eigenvalues of $\nabla^2R$ lie in $[0.01,1.01]$, because the two ridge terms are active on disjoint halves of the segment, yet $\Loss=0.07125<\norm g^2/(2\cdot1.01)=0.0792$. Off the segment the largest eigenvalue is $1.7843$, and the bound with that constant, $0.04486$, holds. The construction is general: for any real cost $c\tp x+\sum_iq_i\EE(\omega_i-a_i\tp x)^+$ and any point $x_S$, the rank-one matrix above makes $x_S$ an equilibrium.

\subsection{Theorem~\ref{thm:laws}}\label{sec:EC-laws}

\begin{proof}{Proof of Theorem~\ref{thm:laws}.}
(a) By Proposition~\ref{prop:nv}, $\Loss=p\int_{q(\alpha_\gamma)}^{q(\alpha)}(F_W(t)-\alpha_\gamma)\,dt$, and $t=q(u)$ gives the formula for either sign of $\gamma$. The profit at service level $v$ is $\Pi(v)=p[\int_0^vq(u)\,du+(\alpha_\gamma-v)q(v)]$, so $\Pi^\star=\Pi(\alpha_\gamma)=p[\alpha_\gamma\underline w+\int_0^{\alpha_\gamma}(\alpha_\gamma-u)\,dq(u)]$, with $\underline w$ the left end of the support. For $W$ uniform on $[0,b]$, $q(u)=bu$, $\Loss=pb(\alpha_\gamma-\alpha)^2/2=pb\gamma^2\alpha_\gamma^2/2$ and $\Pi^\star=pb\alpha_\gamma^2/2$. For the shape bounds write $v=\alpha_\gamma$, $q'$ for the derivative of $q$, $N=\Loss/p$ and, for $\gamma>0$, $M=\int_0^\alpha(v-u)q'(u)\,du$. A nonincreasing density makes $q'$ nondecreasing, so $N\ge q'(\alpha)(v-\alpha)^2/2$ and $M\le q'(\alpha)[v^2-(v-\alpha)^2]/2$, hence $N/(N+M)\ge(v-\alpha)^2/v^2=\gamma^2$; for $\gamma<0$, $N\ge q'(v)(\alpha-v)^2/2$ and $\Pi^\star/p\le q'(v)v^2/2$. A nondecreasing density reverses all inequalities, and $\underline w\ge0$ only lowers the ratio. If demand is nonnegative at the equilibrium, $R(x_S)=G(x_S,x_S)\le G(0,x_S)=0$, so the equilibrium profit is nonnegative and $\Loss\le\Pi^\star$. For $\gamma>0$ let $W$ equal $w_L$ with probability $\beta\in(\alpha,\alpha_\gamma)$ and $w_H>w_L$ otherwise: the equilibrium has net stock $w_L$ and profit $p\alpha_\gamma w_L$, the optimum has net stock $w_H$ and profit $p[\beta w_L+(\alpha_\gamma-\beta)w_H]$, and the ratio of the two tends to zero as $w_L/w_H\to0$. For $\gamma<0$ take $\beta\in(\alpha_\gamma,\alpha)$ and $w_H=w_L(1-\gamma)/\lvert\gamma\rvert$, the largest value that keeps demand nonnegative: the equilibrium keeps the fraction $(\alpha-\beta)(1-\gamma)/(\lvert\gamma\rvert\alpha)$ of the optimal profit, which tends to zero as $\beta\uparrow\alpha$. Mixtures with narrow uniform components have continuous, strictly increasing distribution functions and approach these values.

(b) Let $A=I-\Gamma$ and $m_0=p-c$. Where $x-\Gamma v$ lies in the box $\prod_i[0,b_i]$, $G(x,v)=-m_0\tp x+\frac12(x-\Gamma v)\tp D(x-\Gamma v)$ up to a term independent of $x$, whose stationary point $\Gamma v+D^{-1}m_0$ lies inside the box; so $x_S=A^{-1}D^{-1}m_0$. Likewise $R(x)=-m_0\tp x+\frac12x\tp A\tp DAx$ where $Ax$ is in the box, with minimizer $x^\star=(A\tp DA)^{-1}m_0=A^{-1}D^{-1}\tilde m$, which is in the region exactly when $0\le\tilde m_i\le p_i$. Then $\Pi^\star=\frac12m_0\tp x^\star=\frac12\tilde m\tp D^{-1}\tilde m$, $x_S-x^\star=-A^{-1}D^{-1}\Gamma\tp\tilde m$ and $\Loss=\frac12(x_S-x^\star)\tp A\tp DA(x_S-x^\star)=\frac12\tilde m\tp\Gamma D^{-1}\Gamma\tp\tilde m$. With $u=D^{-1/2}\tilde m$ the ratio is $\norm{D^{-1/2}\Gamma\tp D^{1/2}u}^2/\norm u^2$.\Halmos
\end{proof}

With negative feedback and demand that must stay nonnegative at the equilibrium, a uniform law must start at $\underline w\ge\lvert\gamma\rvert b\alpha$, and part (a) gives $\Loss/\Pi^\star\le\gamma^2/(1+2\lvert\gamma\rvert+2\gamma^2)$, which equals $0.10$ instead of $0.25$ at $\gamma=-0.5$. Numerically, the difference $\Loss/\Pi^\star-\gamma^2$ is zero to $10^{-15}$ for the uniform law on $[0,b]$ on 26 pairs $(\alpha,\gamma)$, positive in all of them for exponential, half-normal and Lomax demand, and negative for increasing densities; the ratio equals the Rayleigh quotient to $10^{-15}$ on 398 random three-product instances.

\subsection{Integer Lot Sizes}\label{sec:EC-lots}

Let $W$ be uniform on $[w_0,w_0+b]$, $X=\lambda\mathbb Z_+$ with $0<\lambda\le b\min\{\alpha,1-\alpha\}$, and $q_\alpha=w_0+\alpha b$. On the region where $x-\gamma v-w_0\in[0,b]$, $G(x,v)=-(p-c)x+\frac p{2b}(x-\gamma v-w_0)^2$, a convex function symmetric about $m(v)=\gamma v+q_\alpha$, so the best responses are the lattice points nearest to $m(v)$, and the equilibria are $\{x\in\lambda\mathbb Z_+:\lvert(1-\gamma)x-q_\alpha\rvert\le\lambda/2\}$: the lattice points in an interval of length $\lambda/(1-\gamma)$ centered at $q_\alpha/(1-\gamma)$. For $0\le\gamma<1$ there is at least one equilibrium, and two adjacent ones $k\lambda<(k+1)\lambda$ when $q_\alpha=(1-\gamma)(k+\frac12)\lambda+\eta$ with $\lvert\eta\rvert\le\gamma\lambda/2$; a direct computation on $R(x)=-(p-c)x+\frac p{2b}((1-\gamma)x-w_0)^2$ gives $R(k\lambda)-R((k+1)\lambda)=p\lambda[\alpha\gamma+(1-\gamma)\eta/b]\ge p\lambda\gamma(\alpha-\frac\lambda{2b})>0$, so the lower equilibrium, which retraining from below reaches, loses an amount of first order in $\gamma$. For $-1\le\gamma<0$ there is at most one equilibrium, and none when $q_\alpha/(1-\gamma)$ is farther than $\lambda/(2(1-\gamma))$ from the lattice, in which case retraining alternates between its two neighbors. If the offset of $q_\alpha$ is uniform relative to the lattice, two equilibria coexist with probability $\gamma/(1-\gamma)$ for $0<\gamma<1/2$, and no equilibrium exists with probability $\lvert\gamma\rvert/(1+\lvert\gamma\rvert)$ for $\gamma<0$; on 2{,}826 random instances the observed frequencies are $30.3\%$ and $25.7\%$, against $31.9\%$ and $26.8\%$ predicted. The equilibrium loses nothing when $\lvert x_S-x^\star\rvert\le\lambda/2$, which holds when the feedback is small relative to the lot.

\section{Proof for Section~\ref{sec:corr}}\label{sec:EC-corr}

\begin{proof}{Proof of Theorem~\ref{thm:sca}.}
Let $s_x(u)=G(u,x)+\ip{g(x)}u+\frac\tau2\norm{u-x}^2$, which is $(m+\tau)$-strongly convex, and $\hat x=\argmin_Xs_x$, $d=\hat x-x$. By Lemma~\ref{lem:smooth}, $\nabla_2G(x,x)=g(x)$, so $\nabla s_x(x)=\nabla_1G(x,x)+g(x)=\nabla R(x)$, and $\nabla R$ is $L$-Lipschitz because $R(x)=c\tp x+\Phi((\Gamma-T)x)$. Optimality of $\hat x$ gives $\ip{\nabla s_x(\hat x)}{x-\hat x}\ge0$, and strong convexity gives $\ip{\nabla s_x(x)-\nabla s_x(\hat x)}{x-\hat x}\ge(m+\tau)\norm d^2$; adding, $\ip{\nabla R(x)}d\le-(m+\tau)\norm d^2$. The point $x+\alpha d$ is feasible, and the descent lemma gives $R(x+\alpha d)\le R(x)+\alpha\ip{\nabla R(x)}d+\frac{L\alpha^2}2\norm d^2$, which is the inequality. By strong convexity $\hat x=x$ if and only if $\ip{\nabla s_x(x)}{u-x}\ge0$ for all $u\in X$, that is, $x$ is stationary for the convex function $R$, hence optimal. For $\alpha\le1$ with $\alpha<2(m+\tau)/L$ the real cost decreases, $\sum_t\norm{d_t}^2<\infty$, and since $\hat x$ is continuous in $x$, every limit point is a fixed point.\Halmos
\end{proof}

For a class of rules affine in parameters, $x_\theta(z)=\Theta\psi(z)$, the term $\ip{g_\theta}{\theta}$ equals $\EE\ip{\Gamma\tp(l+\pi)}{x_\theta(z)}$ up to a constant, so the correction adds $\Gamma\tp(l+\pi_i)$ to the first-stage costs of scenario $i$. For a nonlinear class the surrogate $\EE[F(x_\theta(z),\xi)+\ip{\Gamma\tp(l+\pi)}{x_\theta(z)}]+\frac\tau2\norm{\theta-\vartheta}^2$ is gradient consistent; if its first two terms are $\nu$-weakly convex and $\nabla r$ is $L$-Lipschitz, Theorem~\ref{thm:sca} holds with $m$ replaced by $-\nu$, except that limit points are only stationary points of $r$.

\section{Computational Details}\label{sec:EC-comp}

\subsection{Verification Checks}\label{sec:EC-verif}

The script \texttt{verify\_theory.py} (seed 20261215) runs 30 checks in 53 seconds; all pass. Table~\ref{tab:EC-checks} lists those cited in the paper.

\begin{table}[h]
\TABLE
{Selected Numerical Checks\label{tab:EC-checks}}
{\footnotesize\begin{tabular}{@{}p{0.21\textwidth}p{0.73\textwidth}@{}}
\toprule
Statement & Check and outcome\\
\midrule
Theorem~\ref{thm:sandwich}, Corollary~\ref{cor:bracket} & 90 random two-stage instances with integer first-stage rules: the loss lies in the bracket for all 91 equilibria; with feedback entries of order $0.02$, $0.1$ and $0.4$ the certificate holds for 25 of 30, 20 of 30 and 0 of 31 equilibria, and every equilibrium it certifies is optimal.\\
Theorem~\ref{thm:order} & Scalar newsvendor: $J=0.299964$ against a finite difference of $0.299964$; $\varepsilon_0=0.269$, $C_1=2.65$, $C_2=3.30$; the errors in (a) and (b) are at most $0.149\,C_1\varepsilon^2$ and $0.192\,C_2\varepsilon^2$ at six values with $\lvert\varepsilon\rvert\le\varepsilon_0$.\\
Proposition~\ref{prop:face} & Example~\ref{ex:capacity}: the interior formula fails, the face formula matches, and the point-forecast Hessian is singular; the degenerate variant is not linear in the bias.\\
Proposition~\ref{prop:lp} & Two products with normal demand: the best response is affine to $8.9\times10^{-16}$ and $\Gamma\tp\EE[\pi]=\Gamma\tp T^{-\top}c=(0.44,0.40)$.\\
Proposition~\ref{prop:nv} & 188 cells with $\alpha_\gamma<1$: the normal-fit method wins in 157 (exponential), 169 (gamma, shape 2), 171 (lognormal) and 0 (mirrored gamma, normal) cells; the necessary and sufficient conditions are never contradicted.\\
Theorem~\ref{thm:laws} & 26 pairs $(\alpha,\gamma)$ for the scalar law and 398 three-product instances for the Rayleigh quotient, agreement to $10^{-15}$; two-point families attain ratios near one.\\
Theorem~\ref{thm:sca} & 1{,}980 points of 198 multi-product instances: no violation of the descent inequality, with or without proximal term; in 46 instances the spectral radius of $J$ exceeds one and the corrected iteration still reaches the optimum (relative error $2.8\times10^{-7}$).\\
\bottomrule
\end{tabular}}
{}
\end{table}

\subsection{Case Study}\label{sec:EC-case}

\emph{Data processing.} From the Kaggle release of the San Francisco Bay Area Bike Share data we count as withdrawals the trips that start at one of the 34 San Francisco stations with complete records and as returns the trips that end at one of them (station 82 is excluded for incomplete activity), over the 733 days for which weather is available. For each station and day, demand for bicycles is the maximum over the day of cumulative withdrawals minus returns, and demand for docks is the negative of the minimum. The context is the business-day indicator and the standardized precipitation and mean temperature of the day. The station status file gives the morning stock and the fraction of operating time with at least one bicycle available.

\emph{Calibration.} We regress the daily availability of each station, the share of the operating hours from 6:00 to 22:00 with at least one bicycle, on its morning stock by two-stage least squares with station fixed effects and controls for month, year, business day, precipitation, temperature and wind, instrumenting the morning stock with the previous evening's closing stock and clustering standard errors by station. The slope is $0.00137$ per bicycle, against $0.00141$ by least squares. The first-stage coefficient is $0.99$ and the first-stage $F$ is $174{,}803$, which reflects that the instrument is the regressor lagged by one night. With the elasticity $\eta=1.2$ of \citet{kabra2020}, the feedback of station $i$ is $\gamma_i=\eta\,\bar w_i\,(dA/dx)/\bar A_i$, where $\bar w_i$ and $\bar A_i$ are its mean daily withdrawals and availability. The same regression with daily withdrawals as the outcome gives $0.30$ $[0.11,0.49]$ on all days and $0.24$ $[0.11,0.37]$ on days without stockouts; because the morning stock repeats the closing stock with correlation $0.98$, the instrument carries the previous day's demand, and we do not treat this estimate as causal.

\emph{Training program.} For an affine rule $x_{d,i}=\theta_i\tp z_d$ the training problem over $N$ days is the linear program
\[
\begin{aligned}
\min_{\theta,\,s\ge0,\,o\ge0}\ &\frac1N\sum_{d,i}\bigl[(0.1+\ell_{d,i})x_{d,i}+s_{d,i}+0.5\,o_{d,i}\bigr]\\
\text{s.t.}\ &a_ix_{d,i}+s_{d,i}\ge P_{d,i},\quad x_{d,i}-o_{d,i}\le \mathrm{cap}_i-U_{d,i},\quad 0\le x_{d,i}\le \mathrm{cap}_i,\quad \textstyle\sum_ix_{d,i}\le350,
\end{aligned}
\]
where $P$ and $U$ are the peak and trough demands. DFL uses $\ell=0$ and $a_i=1$ on data generated by the previous rule; the real optimum substitutes the response, with $a_i=1-\gamma_i$, $P_{d,i}$ replaced by $P_{d,i}-\gamma_i\bar x_i$ and $\ell_{d,i}=-\gamma_i$ (the value of induced trips); the corrected method uses $\ell_{d,i}=\hat\gamma_i(-1+\pi_{d,i})=-\hat\gamma_i\mathbf 1\{P_{d,i}\le x^{\rm dep}_{d,i}\}$, where $-1$ is the value of an induced trip and $\pi_{d,i}=\mathbf 1\{P_{d,i}>x^{\rm dep}_{d,i}\}$ the dual of the shortage constraint at the deployed decision. Rules are required to be feasible on training days; on test days they are clipped to $[0,\mathrm{cap}_i]$ and scaled down proportionally if they exceed the fleet, and forecast rules are repaired in the same way. 

\subsection{Experiments Added After the Main Run}\label{sec:EC-nb4}

A fourth notebook ran the $0.25\times$ scenario, methods (vi) and (vii), two variants of the correction and a comparison of solvers, with the protocol of Section~\ref{sec:case}. It solved 2{,}599 linear and 1{,}201 quadratic programs with Gurobi in 1 hour and 53 minutes and reproduced the losses of the main run in all ten splits at $1\times$ and $0.5\times$.

\emph{The SAA rule.} For each station the rule regresses the peak and the trough on the context by least squares and keeps the in-sample residuals of the training days. On each day it adds these residuals to the day's predictions and chooses the stocks that minimize the positioning cost plus the average lost trips and overflow penalties over the resulting scenarios, within the docks and the fleet. This is the empirical-residual SAA of \citet{kannan2025} with a linear model. A multiplier on the fleet constraint separates the problem by station, and bisection on the multiplier and on each station's right derivative solves it; on 42 test days of the first split it agrees with the linear program solved by HiGHS to within $1.2\times10^{-10}$ in objective value. Each retraining round refits the regressions to the peaks that the previous rule generates on the training days. The rule converged in all 70 runs, in 1 to 25 rounds, and never filled the fleet.

\emph{The plug-in program.} Table~\ref{tab:EC-plugin} compares method (vi) with the dual correction. Retrained, the plug-in program converged in 179 of 180 runs, in 2.3 to 6.1 rounds on average for each scenario and $\hat\Gamma$, except 15.8 with the pooled $\hat\Gamma$ under stress, while the damped correction needed 10.5 to 29.4. The paired difference between the two retrained methods is at most $0.010$ trips per day in absolute value, and its 95\% interval excludes zero in 1 of the 18 cells.

\begin{table}[h]
\TABLE
{Plug-in Program and Dual Correction with a Misspecified $\hat\Gamma$ (Loss in Trips per Day)\label{tab:EC-plugin}}
{\footnotesize\begin{tabular}{@{}lccccccccc@{}}
\toprule
& \multicolumn{3}{c}{$\hat\Gamma=0.7\,\Gamma$} & \multicolumn{3}{c}{$\hat\Gamma=1.3\,\Gamma$} & \multicolumn{3}{c}{Pooled $\hat\Gamma$}\\
\cmidrule(lr){2-4}\cmidrule(lr){5-7}\cmidrule(l){8-10}
Feedback & Once & Retrained & Dual & Once & Retrained & Dual & Once & Retrained & Dual\\
\midrule
$0.25\times$ & $0.003$ & $0.000$ & $0.000$ & $0.007$ & $0.005$ & $0.005$ & $0.018$ & $0.017$ & $0.017$\\
$0.5\times$ & $-0.011$ & $-0.011$ & $-0.010$ & $0.027$ & $0.022$ & $0.023$ & $0.006$ & $0.003$ & $0.004$\\
$1\times$ & $0.010$ & $0.012$ & $0.009$ & $0.117$ & $0.106$ & $0.106$ & $0.095$ & $0.103$ & $0.099$\\
$1.5\times$ & $0.072$ & $0.073$ & $0.069$ & $0.164$ & $0.154$ & $0.152$ & $0.333$ & $0.338$ & $0.333$\\
$2\times$ & $0.253$ & $0.245$ & $0.245$ & $0.150$ & $0.133$ & $0.127$ & $0.606$ & $0.609$ & $0.599$\\
Stress & $0.471$ & $0.385$ & $0.395$ & $0.319$ & $0.198$ & $0.194$ & $7.675$ & $8.032$ & $8.023$\\
\bottomrule
\end{tabular}}
{\emph{Notes.} Means over 10 splits. Once: the plug-in program on the historical data. Retrained: the plug-in program at its equilibrium. Dual: the damped correction of Table~\ref{tab:main}.}
\end{table}

\emph{Variants of the correction.} With the full step $\alpha=1$, Algorithm~\ref{alg:dc} converged in all 40 runs at $1\times$, in 4.5 to 5.0 rounds on average for each $\hat\Gamma$, and in 39 of 40 under stress, in 12.0 to 16.3 rounds, against 29 of 40 for the damped iteration. We also added the proximal term $\frac\tau2(\theta-\theta_t)\tp(I\otimes Z\tp Z/N)(\theta-\theta_t)$, with $\tau=0.2$ and the full step. Under stress this iteration met the tolerance in none of the 40 runs within 30 rounds; the last change of a training decision was between $0.04$ and $0.30$ bicycles, and the losses at the last round were within $0.17$ trips per day of the damped ones.

\subsection{Spillovers Between Stations}\label{sec:EC-spill}

A fifth notebook, with the protocol of Section~\ref{sec:case}, lets a bicycle at station $j$ draw riders from nearby stations: it raises the peak at $j$ by $\gamma_j$ and lowers the other peaks by $\gamma_j/2$ in total, in proportion to $\exp(-d_{ij}/0.5\,\mathrm{km})$, where $d_{ij}$ is the distance between the stations. All 1{,}156 entries of $\Gamma$ are then nonzero, and the five nearest stations carry on average half of each spillover. The corrected program still changes only costs, $\ell_{d,j}=-\sum_i\hat\Gamma_{ij}\mathbf 1\{P_{d,i}\le x^{\rm dep}_{d,i}\}$, while each shortage constraint of the plug-in program involves every station; the real optimum is this program with $\hat\Gamma=\Gamma$. Gurobi solved the 3{,}824 linear programs of the notebook in 1 hour and 34 minutes.

\begin{table}[h]
\TABLE
{Loss with Spillovers Between Stations, by $\hat\Gamma$ (Trips per Day, Means over 10 Splits)\label{tab:EC-spill}}
{\footnotesize\begin{tabular}{@{}lccccccc@{}}
\toprule
& & \multicolumn{3}{c}{Dual correction} & \multicolumn{3}{c}{Plug-in program}\\
\cmidrule(lr){3-5}\cmidrule(l){6-8}
Feedback & DFL & $\Gamma$ & $1.3\,\Gamma$ & $\mathrm{diag}\,\Gamma$ & $1.3\,\Gamma$ & $\mathrm{diag}\,\Gamma$ & Five nearest\\
\midrule
$1\times$ & $0.043$ & $-0.001$ & $0.024$ & $0.174$ & $0.021$ & $0.174$ & $0.065$\\
$2\times$ & $0.286$ & $-0.001$ & $0.111$ & $0.714$ & $0.111$ & $0.716$ & $0.233$\\
Stress & $9.127$ & $0.001$ & $0.481$ & $0.619$ & $0.484$ & $0.619$ & $0.199$\\
\bottomrule
\end{tabular}}
{}
\end{table}

With the exact $\Gamma$ the correction removes the loss, and with the same $\hat\Gamma=1.3\,\Gamma$ the two methods reach the same equilibria: the 95\% interval of their paired difference contains zero at every strength, with half-width at most $0.015$. The diagonal doubles the net effect of a bicycle, and ignoring the spillovers is worse than not correcting at all. At $1\times$ and $2\times$ the diagonal correction loses $0.130$ $[0.043,0.218]$ and $0.428$ $[0.246,0.610]$ more than DFL, in 8 and 9 of the 10 splits, or $[-0.034,0.294]$ and $[0.087,0.770]$ with the correction of \citet{nadeau2003}.

A dense $\hat\Gamma$ adds $Nn(n-1)p=2{,}629{,}968$ nonzeros to the 438{,}328 of the corrected program, with $N=586$ days, $n=34$ stations and $p=4$ coefficients per rule. Over three repetitions at $1\times$, Gurobi's median solve time was $6.83$ seconds for the dense program, $0.62$ for the corrected one and $1.41$ with five neighbors. With $\hat\Gamma=1.3\,\Gamma$ the plug-in program met the stopping rule in all 30 runs and the damped correction in 7. Every run settled, however: from some round on, its training cost stayed within $0.01$ trips per day of its final value, a retrospective measure fixed before the run. At $1\times$, $2\times$ and under stress the plug-in program took on average $2.50$, $1.88$ and $1.32$ times as long as the correction to settle, and longer in 10, 9 and 5 of the 10 splits. With the exact $\Gamma$ the correction stayed within $0.01$ of the optimal training cost after $0.66$, $0.80$ and $1.74$ times the time to build and solve the dense optimum once. At 34 stations the gain in time is modest, and absent under stress; the difference in size grows with $n^2$.

\subsection{The Dual Bracket in the Case Study}\label{sec:EC-bracket}

Let $P^S_{d,i}=P^0_{d,i}+\gamma_i(x^S_{d,i}-\bar x_i)$ be the peak that DFL's equilibrium generates on test day $d$ at station $i$, and let $\hat\Delta_{d,i}=\hat\gamma_i(x_{d,i}-x^S_{d,i})$ be the modeled change in demand if a competing rule $x$ replaced $x_S$. The historical deficit $B$ is the mean over test days of the difference in controllable cost between $x$ and $x_S$ at the peaks $P^S$; the revenue from induced trips is the same for both rules on those data and cancels. For the shortage constraint, $l+\pi=-\mathbf 1\{P\le x\}$, so Theorem~\ref{thm:sandwich} becomes
\[
B-\frac1{N}\sum_{d,i}\mathbf 1\{P^S_{d,i}\le x_{d,i}\}\hat\Delta_{d,i}\ \le\ R(x)-R(x_S)\ \le\ B-\frac1{N}\sum_{d,i}\mathbf 1\{P^S_{d,i}+\hat\Delta_{d,i}\le x_{d,i}\}\hat\Delta_{d,i},
\]
where $N$ is the number of test days and the inequalities are guaranteed when $\hat\Gamma=\Gamma$. They hold station by station and day by day, so the sample means satisfy them exactly, and containment in Table~\ref{tab:bracket} checks the code rather than estimating a probability. The real difference uses the true feedback for both rules. A third notebook recomputes every equilibrium with the protocol of the main run, solving 2{,}218 linear programs in 45 minutes with Gurobi; Table~\ref{tab:EC-bracket} completes Table~\ref{tab:bracket} with the two remaining scenarios.

\begin{table}[h]
\TABLE
{The Dual Bracket at $0.5\times$ and $1.5\times$ the Calibrated Feedback (Trips per Day)\label{tab:EC-bracket}}
{\footnotesize\begin{tabular}{@{}llcccccc@{}}
\toprule
& & & & & \multicolumn{3}{c}{Correct sign, misspecified $\hat\Gamma$}\\
\cmidrule(l){6-8}
Feedback & Rule $x$ & Backtest deficit & Bracket, exact $\Gamma$ & Real difference & $-30\%$ & $+30\%$ & Pooled\\
\midrule
$0.5\times$ & Real optimum & $0.117$ & $[-0.0383,-0.0377]$ & $-0.0382$ & 7 & 7 & 8\\
 & Corrected, pooled $\Gamma$ & $0.092$ & $[-0.0341,-0.0338]$ & $-0.0340$ & 6 & 9 & 10\\
 & Quantile forecast & $5.735$ & $[4.823,4.824]$ & $4.824$ & 10 & 10 & 10\\
 & Mean forecast & $13.173$ & $[14.089,14.105]$ & $14.096$ & 10 & 10 & 10\\
\midrule
$1.5\times$ & Real optimum & $1.514$ & $[-0.790,-0.781]$ & $-0.787$ & 7 & 10 & 9\\
 & Corrected, pooled $\Gamma$ & $1.178$ & $[-0.457,-0.450]$ & $-0.454$ & 3 & 10 & 10\\
 & Quantile forecast & $6.063$ & $[3.191,3.203]$ & $3.197$ & 10 & 10 & 10\\
 & Mean forecast & $14.230$ & $[17.010,17.179]$ & $17.093$ & 10 & 10 & 10\\
\bottomrule
\end{tabular}}
{\emph{Notes.} As in Table~\ref{tab:bracket}. At $0.5\times$ the real optimum fitted on the training days is worse than DFL on the test days in 3 of 10 splits, which is why misspecified brackets that call it better are counted as wrong.}
\end{table}

\end{document}